\documentclass[11pt,reqno]{amsart}

\usepackage[a4paper,margin=2.6cm]{geometry}
\allowdisplaybreaks
\usepackage{amsmath,amssymb,amsthm,mathtools,enumitem,booktabs,array}
\usepackage[breaklinks=true,colorlinks=true,linkcolor=blue,citecolor=red,urlcolor=blue,psdextra,pdfencoding=auto]{hyperref}
\newcommand{\arxiv}[1]{\href{https://arxiv.org/abs/#1}{arXiv:#1}}

\usepackage{orcidlink}

\newcommand\Sp{\mathrm{Sp}}
\newcommand\SU{\mathrm{SU}}
\newcommand\U{\mathrm{U}}

\DeclareMathOperator{\Ad}{Ad}
\DeclareMathOperator{\ad}{ad}

\DeclareMathOperator{\tr}{tr}

\DeclareMathOperator{\diag}{diag}

\newcommand{\g}{\mathfrak{g}}

\newcommand{\su}{\mathfrak{su}}

\newcommand\br{\mathbb{R}}
\newcommand\bc{\mathbb{C}}
\newcommand\Q{\mathbb{Q}}
\newcommand\Z{\mathbb{Z}}
\newcommand\bh{\mathbb{H}}
\newcommand\bo{\mathbb{O}}
\newcommand\rk{\operatorname{rk}}
\newcommand\Ker{\operatorname{Ker}}

\renewcommand\Re{\operatorname{Re}}
\newcommand\Span{\operatorname{Span}}
\newcommand\Tr{\operatorname{Tr}}

\newcommand\SO{\mathrm{SO}}

\newcommand\Sym{\operatorname{Sym}}
\newcommand\Skew{\operatorname{Skew}}

\newcommand\cD{\mathcal{D}}

\newcommand\sK{\mathsf{K}}
\newcommand\sS{\mathsf{S}}
\newcommand\sT{\mathsf{T}}

\newcommand\h{\mathfrak{h}}
\newcommand\m{\mathfrak{m}}

\newcommand\so{\mathfrak{so}}
\newcommand\spg{\mathfrak{sp}}

\newcommand\ug{\mathfrak{u}}

\newcommand\Img{\operatorname{Im}}

\newcommand\Mat{\operatorname{Mat}}

\renewcommand\Re{\operatorname{Re}}

\newcommand\Fp{\mathbb{F}_{p}}
\newcommand\ir{\mathbf{i}}
\newcommand\jr{\mathbf{j}}
\newcommand\kr{\mathbf{k}}

\newcommand\cB{\mathcal{B}}

\newcommand\Tnew{\sT_{\mathrm{new}}}
\newcommand\Dnew{\cD_{\mathrm{new}}}

\newcommand\code[1]{\texttt{#1}}

\newtheorem{theorem}{Theorem}[section]
\newtheorem{proposition}[theorem]{Proposition}
\newtheorem{lemma}[theorem]{Lemma}

\newtheorem{maintheorem}{Theorem}

\newtheorem{maincorollary}[maintheorem]{Corollary}
\theoremstyle{definition}

\theoremstyle{remark}
\newtheorem{remark}[theorem]{Remark}

\numberwithin{equation}{section}

\begin{document}
	
	\title[Quadratic Killing tensors on classical symmetric spaces]{Quadratic Killing tensor fields on the classical symmetric spaces of types AII, AIII, CI, CII and DIII}
	
	\author[An Ky Nguyen]{An Ky Nguyen \orcidlink{0009-0001-8929-7060}}
	\address{Department of Mathematical and Physical Sciences, La Trobe University, Melbourne, Victoria, 3086, Australia}
	\email{AnKy.Nguyen@latrobe.edu.au}
	
	\author[Yuri Nikolayevsky]{Yuri Nikolayevsky \orcidlink{0000-0002-9528-1882}}
	\address{Department of Mathematical and Physical Sciences, La Trobe University, Melbourne, Victoria, 3086, Australia}
	\email{y.nikolayevsky@latrobe.edu.au}
	
	
	\begin{abstract}
		A Killing tensor field on a Riemannian manifold is \emph{decomposable} if it lies in the subalgebra generated by Killing vector fields; equivalently, the associated polynomial first integral of the geodesic flow can be expressed as a polynomial in the linear integrals derived from infinitesimal isometries. We prove that every quadratic Killing tensor field is decomposable on the compact symmetric spaces $\SO(2n)/\U(n)$, $\SU(2n)/\Sp(n)$, $\Sp(n)/\U(n)$ for all $n$, on all complex Grassmannians $\SU(k+\ell)/\mathrm S(\U(k)\times\U(\ell))$, and on all quaternionic Grassmannians $\Sp(k+\ell)/(\Sp(k)\times\Sp(\ell))$ with $\min(k,\ell)\ge2$. The proof reduces the question of decomposability to linear algebra on the tangent space at a point, uses vanishing formulas for tangent quadruples with commuting entries, and uses induction along chains of totally geodesic submanifolds. The five families under consideration fall into two structural umbrellas: those where totally geodesic submanifolds arise by deleting one index from the matrix model, and those where they arise by deleting a row or column. We demonstrate how a unified argument applies to both classes. The remaining finite number of low-dimensional cases is resolved via exact rank computations.
	\end{abstract}
	
	\maketitle
	
	\section{Introduction}\label{sec:intro}
	Conserved quantities of the geodesic flow serve as some of the most powerful tools to understand the geometry of a Riemannian manifold. Killing vector fields provide conserved quantities which are linear in velocities, by Noether's principle. Killing tensor fields generalise this concept to higher order: a symmetric tensor field $K$ of degree $d$ on $(M,g)$ is a Killing tensor if $\nabla_{(j}K_{i_{1}\dots i_{d})}=0$, which implies that $\xi\mapsto K(\xi,\dots,\xi)$ is a homogeneous polynomial first integral of the geodesic flow. These tensors form a graded commutative algebra $\sK(M)$ with respect to the symmetric product. The subalgebra $\sS(M)$ generated by Killing vectors consists of \emph{decomposable} Killing tensors. A decomposable Killing tensor field does not give us extra conservation laws beyond those coming from the isometry group, whilst an indecomposable Killing tensor indicates a true hidden symmetry \cite{East}. Classical examples include the Carter constant for Kerr metrics~\cite{Car}, explained by Walker and Penrose~\cite{WP}.
	
	On manifolds of constant curvature, all Killing tensors are decomposable~\cite{Tho,ST1,Tak}. This also holds for complex projective spaces~\cite{East,ST2}. Motivated by these previous work and due to the significance of symmetric spaces in finite-dimensional integrable systems, Bolsinov, Matveev, Miranda, and Tabachnikov asked whether all Killing tensors on symmetric spaces are decomposable~\cite[Question~3.9]{BMMT}. However, the answer is no, already for rank one symmetric spaces and quadratic Killing tensors: the quaternionic projective spaces $\bh P^{n}$ ($n\ge3$) and the Cayley plane $\bo P^{2}$ contains indecomposable quadratic Killing tensor fields~\cite{MN1}, and so does $\mathrm E_{6}/\mathrm F_{4}$~\cite{EL}. On the other hand, every quadratic Killing tensor field on a compact classical Lie group with a bi-invariant metric is decomposable~\cite{MNN}. The same holds on the real Grassmannians $\SO(p+q)/(\SO(p)\times\SO(q))$ and on the spaces $\mathrm{SL}(n,\br)/\SO(n)$ (equivalently, on the dual compact symmetric spaces $\SU(n)/\SO(n)$ of type AI)~\cite{NN}. Thus the answer to the proposed decomposability question depends on the interaction between curvature, representation theory, and the algebra generated by the infinitesimal isometries. Among the irreducible classical symmetric spaces, it remained open at the quadratic level precisely for the types AII, AIII, CI, CII and DIII. These are the spaces treated in the present paper.
	
	\subsection{Main results}
	
	We address the remaining five families of irreducible compact symmetric spaces:
	\begin{center}
		\begin{tabular}{lll}
			\phantomsection\label{fam:I}(I) & $\SO(2n)/\U(n)$, & type DIII,\\
			\phantomsection\label{fam:II}(II) & $\SU(2n)/\Sp(n)$, & type AII,\\
			\phantomsection\label{fam:III}(III) & $\Sp(n)/\U(n)$, & type CI,\\
			\phantomsection\label{fam:IV}(IV) & $G^{\bc}_{k,\ell}=\SU(k+\ell)/\mathrm{S}(\U(k)\times\U(\ell))$, & type AIII,\\
			\phantomsection\label{fam:V}(V) & $G^{\bh}_{k,\ell}=\Sp(k+\ell)/(\Sp(k)\times\Sp(\ell))$, & type CII.
		\end{tabular}
	\end{center}

	\begin{maintheorem}\label{t:A}
		Every quadratic Killing tensor field is decomposable on the compact symmetric spaces
		\(
		\SO(2n)/\U(n), \SU(2n)/\Sp(n), \Sp(n)/\U(n),
		\)
		for every $n\ge1$.
	\end{maintheorem}
	
	\begin{maintheorem}\label{t:B}
		Every quadratic Killing tensor field is decomposable on each of the following compact symmetric spaces:
		\begin{enumerate}[label=\textup{(\roman*)}, leftmargin=2em]
			\item\label{i:B-i} the complex Grassmannians $G^{\bc}_{k,\ell}$, for all $k,\ell\geq 1$;
			\item\label{i:B-ii} the quaternionic Grassmannians $G^{\bh}_{k,\ell}$, for all $k,\ell\geq 2$.
		\end{enumerate}
	\end{maintheorem}

	\begin{remark}\label{r:main_remarks}\hfill
		
		\begin{enumerate}[label=\textup{(\arabic*)},leftmargin=2em]
			\item\label{i:rem-HP} The hypothesis $\min(k,\ell)\ge2$ in Theorem~\ref{t:B}\ref{i:B-ii} cannot be removed: the quaternionic projective space $G^{\bh}_{1,n}=\bh P^{n}$ carries indecomposable quadratic Killing tensor fields for every $n\ge3$~\cite{MN1}.
			\item\label{i:rem-dual} By the duality theorem~\cite[Theorem~2]{MN2}, all quadratic Killing tensor fields on an irreducible Riemannian symmetric space are decomposable if and only if the same holds on its dual. Consequently, the conclusions of Theorems~\ref{t:A} and~\ref{t:B} also hold for the non-compact Riemannian symmetric spaces dual to the spaces listed there.
		\end{enumerate}
	\end{remark}
	
	By \'E.~Cartan's classification~\cite[Chapter~X]{Hel}, the \emph{irreducible classical symmetric spaces of compact type} comprise the compact simple Lie groups (types $\mathrm A_{n}$, $\mathrm B_{n}$, $\mathrm C_{n}$, and $\mathrm D_{n}$) together with the quotient spaces of types AI, AII, AIII, BDI, CI, CII, and DIII. The decomposability of quadratic Killing tensor fields is now completely determined across this entire classification. The compact simple Lie groups were settled in~\cite{MNN}, while types AI and BDI were treated in~\cite{NN}. The present work resolves the remaining five types (AII, AIII, CI, CII, and DIII), with the single exception of the quaternionic projective spaces $G^{\bh}_{1,n}=\bh P^{n}$. Of these, $\bh P^{1}\cong S^{4}$ has constant curvature~\cite{Tho,ST1,Tak}, and $\bh P^{2}$ is covered by~\cite[Theorem~4(a)]{MN2} and~\cite[Theorem~1]{DN}. By \hyperref[i:rem-dual]{Remark~\ref*{r:main_remarks}}, these results extend directly to the non-compact dual spaces. Thus, we obtain the following primary result.
	\begin{maincorollary}\label{c:classical}
		Let $M$ be a simply connected irreducible classical Riemannian symmetric space. Then every quadratic Killing tensor field on $M$ is decomposable if and only if $M$ is not homothetic to the quaternionic projective space $\bh P^{n}$ or to the quaternionic hyperbolic space $\bh H^{n}$ for any $n\ge3$.
	\end{maincorollary}

\subsection{Strategy of the proof}\label{ss:strategy}

\emph{Step~1: Pointwise linear algebra.} By Proposition~\ref{p:topslot}, all quadratic Killing tensor fields on $M=G/H$ are decomposable if and only if $\sT(\m)=\cD(\m)$. Here, $\sT(\m)$ is the space of $4$-linear forms on $\m\cong T_{o}M$ satisfying the identities~\eqref{eq:K2c}, \eqref{eq:K21}, and~\eqref{eq:K22}, and $\cD(\m)$ is the image of $\Sym^{2}\h^{*}$ under $Q\mapsto K_{Q}$. Since $\cD(\m)\subseteq\sT(\m)$ and $\dim\cD(\m)=\binom{\dim\h+1}{2}$ (Lemmas~\ref{l:KQ} and~\ref{l:nosyz}), it suffices to establish the upper bound $\dim\sT(\m)\le\dim\cD(\m)$.

\emph{Step~2: Reduction to totally geodesic submanifolds.} Deleting an index from the matrix model yields totally geodesic submanifolds $M_{r}$ of the same family with reduced parameters. Assuming inductively that $\sT(\m_{r})=\cD(\m_{r})$, Propositions~\ref{p:gluing} and~\ref{p:reduction} reduce the equality $\sT(\m)=\cD(\m)$ to the dimension bound $\dim\sT'(\m)\le\dim\cD'(\m)$, where $\sT'(\m)$ consists of the tensors in $\sT(\m)$ vanishing on all $\m_{r}$, and $\dim\cD'(\m)$ is explicitly computable.

\emph{Step~3: Asymptotic vanishing.} Elements of $\sT'(\m)$ vanish on quadruples of basis vectors contained in a common $\m_{r}$, while elements of $\sT(\m)$ vanish on quadruples with degenerate commutation patterns (Lemmas~\ref{l:four}, \ref{t:E}, and Proposition~\ref{p:quadruples}). Index counting shows that for sufficiently large parameters, every quadruple falls into one of these categories, forcing $\sT'(\m)=0=\cD'(\m)$. This yields the inductive steps for $n\ge6$ in families~\hyperref[fam:I]{(I)}--\hyperref[fam:III]{(III)} (Theorem~\ref{t:single-step}; the case $n=6$ requires one additional identity) and for $\ell\ge5$ or $(k,\ell)\in\{(3,4),(4,4)\}$ in families~\hyperref[fam:IV]{(IV)} and~\hyperref[fam:V]{(V)} (Theorems~\ref{t:row-step}--\ref{t:two-reduction}).

\emph{Step~4: Base cases.} The finitely many remaining low-dimensional spaces are resolved via prior results or exact computer-assisted certificates (Sections~\ref{s:method}--\ref{s:cert-rowcol}). These certificates perform rank computations over $\Q$, or over $\Fp$ lifted to $\Q$ via Lemma~\ref{l:lift}, to bound the dimension of the top-slot space by the known dimension of its decomposable part (Propositions~\ref{p:squeeze}, \ref{p:codim1}, and~\ref{p:characters}). The structural dependencies are summarised in Table~\ref{tab:structure}.

	\subsection{Organisation}
	Section~\ref{s:prel} collects the preliminaries. Section~\ref{s:method-general} proves the general gluing and reduction statements, and Section~\ref{s:umbrellas} explains the two classes of families. Sections~\ref{s:single} and~\ref{s:rowcol} carry out the inductions for Theorems~\ref{t:A} and~\ref{t:B}, respectively. Section~\ref{s:method} describes the exact computational methods, and Sections~\ref{s:cert-single} and~\ref{s:cert-rowcol} the individual certificates. Section~\ref{s:proofs} completes the proofs of Theorems~\ref{t:A} and~\ref{t:B}. All computational certificates are available as ancillary files to the arXiv version of this paper.

	\section{Preliminaries}
	\label{s:prel}
	
	We refer the reader to~\cite{Hel,Loo} for the general theory of symmetric spaces.
	
	\subsection{Symmetric spaces and top-slot tensors}
	\label{ss:topslot}
	
	Let $M=G/H$ denote a connected, simply connected, irreducible Riemannian globally symmetric space of compact type. Here $G$ is the identity component of the isometry group of $M$, and $H$ is the isotropy subgroup at a fixed base point $o\in M$. At the Lie algebra level, we have the Cartan decomposition
	\[
	\g=\h\oplus\m,\qquad[\h,\m]\subseteq\m,\qquad[\m,\m]\subseteq\h,
	\]
	where $\h$ is the Lie algebra of $H$ and $\m$ is the orthogonal complement of $\h$ in $\g$ with respect to the Killing form $B_{\g}$ of $\g$. Under the standard identification $\m\cong T_{o}M$, the curvature tensor of $M$ at the origin is given by
	\begin{equation}\label{eq:curv}
		R(X,Y)Z=-[[X,Y],Z],\qquad X,Y,Z\in\m.
	\end{equation}
	
	Because $\g$ is compact, the negative of the Killing form, $-B_{\g}$, is positive definite. We fix an $\Ad(G)$-invariant inner product $\langle\cdot,\cdot\rangle$ on $\g$; in the matrix models considered below, this is a positive multiple of the form $(X,Y)\mapsto-\Re\Tr(XY)$. For the five families under consideration, $\g$ is simple, meaning this inner product is a positive multiple of $-B_{\g}$. The Riemannian metric on $M$ then coincides with the restriction of $\langle\cdot,\cdot\rangle$ to $\m$, up to a positive scalar factor on each irreducible component. None of our arguments depend on this specific normalisation. Each operator $\ad(X)$ for $X\in\g$ is skew-adjoint, and we have $\h\perp\m$. The \emph{rank} of $M$ is defined as the dimension of a maximal abelian subspace of $\m$; any two such subspaces are conjugate under the adjoint action of $H$~\cite[Ch.~V, \S6]{Hel}. Provided $\operatorname{rank}M\ge2$, the space $M$ has non-constant sectional curvature, because any pair of commuting, linearly independent vectors in $\m$ spans a flat totally geodesic plane.
	
	Let $V(\m)$ denote the vector space of $4$-linear forms $K$ on $\m$ satisfying the following symmetries for all $X,Y,Z,P\in\m$:
	\begin{equation}\label{eq:K2c}
		K(X,Y,Z,P)=K(Y,X,Z,P)=K(X,Y,P,Z),\qquad\sigma_{X,Y,Z}\bigl(K(P,X,Y,Z)\bigr)=0,
	\end{equation}
	where $\sigma_{X,Y,Z}$ denotes the cyclic sum over the variables $(X,Y,Z)$. For any $X,P\in\m$ and $K\in V(\m)$, we define two specific evaluations:
	\begin{align}
		L^{21}_{X,P}(K)&=K(X,X,P,R(X,P)P)-K(P,P,X,R(P,X)X),\label{eq:K21}\\
		L^{22}_{X,P}(K)&=K(X,X,R(X,P)P,R(X,P)P)-K(P,P,R(P,X)X,R(P,X)X),\label{eq:K22}
	\end{align}
	and we introduce the subspaces
	\begin{align*}
		\sT_{(3)}(\m)&=\{K\in V(\m):L^{21}_{X,P}(K)=0\text{ for all }X,P\in\m\},\\
		\sT(\m)&=\{K\in\sT_{(3)}(\m):L^{22}_{X,P}(K)=0\text{ for all }X,P\in\m\}.
	\end{align*}
	We refer to the vanishing conditions $L^{21}=0$ and $L^{22}=0$ as the \emph{K21} and \emph{K22} identities, respectively. Given a quadratic form $Q\in\Sym^{2}\h^{*}$, we associate to it the $4$-linear form $K_{Q}$ on $\m$ defined by
	\begin{equation}\label{eq:KQ}
		K_{Q}(X,Y,Z,P)=\tfrac12\bigl(Q([X,P],[Y,Z])+Q([X,Z],[Y,P])\bigr),
	\end{equation}
	which satisfies $K_{Q}(X,X,P,P)=Q([X,P],[X,P])$. This yields a linear map
	\[
	\Phi_{M}\colon\Sym^{2}\h^{*}\to V(\m),\quad Q\mapsto K_{Q},\qquad\cD(\m)=\Img\Phi_{M}.
	\]
	
	The entire analysis in this paper rests on the following necessary and sufficient condition for the decomposability of quadratic Killing tensor fields, established in~\cite{MN2,MNN}.
	
	\begin{proposition}[{\cite[Theorem~3 and Remark~3]{MN2}; \cite[Proposition~1]{MNN}}]\label{p:topslot}
		Let $M$ be an irreducible simply connected Riemannian globally symmetric space. Every quadratic Killing tensor field on $M$ is decomposable if and only if $\sT(\m)=\cD(\m)$.
	\end{proposition}
	
	Here, $\sT(\m)$ represents the space of top-slot tensors introduced in~\cite[Theorem~3]{MN2}: every quadratic Killing tensor field can be expressed as a sum of top-slot fields evaluated at points of $M$. At the base point $o$, these top-slot fields are described in normal coordinates by the quartic polynomials $(X,P)\mapsto K(X,X,P,P)$ for $K\in\sT(\m)$, and the decomposable fields correspond precisely to those with $K\in\cD(\m)$~\cite[Remark~3]{MN2}. Although the first defining identity in~\cite[Theorem~3(c)]{MN2} is written as $K(X,X,X,P)=0$, this condition is equivalent to the cyclic identity in~\eqref{eq:K2c} for forms possessing the pair symmetries, as demonstrated in Lemma~\ref{l:pairings}\ref{i:pair-v}. Because $\sT(\m)$ is a linear subspace of the finite-dimensional space $V(\m)$, the decomposability of quadratic Killing tensor fields is ultimately reduced to a finite-dimensional linear algebra problem on $\m$.
	
	\begin{lemma}\label{l:KQ}
		$\cD(\m)\subseteq\sT(\m)$.
	\end{lemma}
	
	\begin{proof}
		The pair symmetries required in~\eqref{eq:K2c} follow directly from~\eqref{eq:KQ} and the symmetry of $Q$. To verify the cyclic identity, we expand $\sigma_{X,Y,Z}K_{Q}(P,X,Y,Z)$; the three terms contribute $\tfrac12\bigl(Q([P,Z],[X,Y])+Q([P,Y],[X,Z])\bigr)$ and its cyclic permutations, which cancel in pairs due to the antisymmetry of the Lie bracket. To evaluate the \hyperref[eq:K21]{K21} and \hyperref[eq:K22]{K22} conditions, let $Z=[X,P]$, $W=R(X,P)P=-[Z,P]$, and $W'=R(P,X)X=[Z,X]$. Using~\eqref{eq:KQ}, we find $K_{Q}(X,X,P,W)=Q([X,W],Z)$ and $K_{Q}(P,P,X,W')=-Q([P,W'],Z)$. Consequently,
		\begin{align*}
			L^{21}_{X,P}(K_{Q}) &=Q\bigl(Z,[X,W]+[P,W']\bigr), \quad \text{and}\\ L^{22}_{X,P}(K_{Q})&=Q([X,W],[X,W])-Q([P,W'],[P,W']).
		\end{align*}
		The Jacobi identity implies $[X,W]+[P,W']=-[X,[Z,P]]+[P,[Z,X]]=-[Z,[X,P]]=-[Z,Z]=0$. Thus $[P,W']=-[X,W]$, which forces both $L^{21}_{X,P}(K_{Q})$ and $L^{22}_{X,P}(K_{Q})$ to vanish.
	\end{proof}
	
	\begin{lemma}\label{l:pairings}
		In \textup{(i)}--\textup{(iv)}, let $K\in V(\m)$.
		\begin{enumerate}[label=\textup{(\roman*)},leftmargin=2em]
			\item\label{i:pair-i} $K(X,Y,Z,P)=K(Z,P,X,Y)$.
			\item\label{i:pair-ii} Let $(F_{u})$ be a basis of $\m$ and write $K(u,v,w,x)=K(F_{u},F_{v},F_{w},F_{x})$. For every $4$-tuple $(a,b,c,d)$ of indices, the cyclic identity in~\eqref{eq:K2c} with first argument $F_{a}$ reads $K(a,b,c,d)+K(a,c,b,d)+K(a,d,b,c)=0$, and each term depends only on one of the three pairings $\{\{a,b\},\{c,d\}\}$, $\{\{a,c\},\{b,d\}\}$, $\{\{a,d\},\{b,c\}\}$ of the multiset $\{a,b,c,d\}$. Hence the cyclic identity states that the sum of the values of $K$ over the three pairings \textup{(}counted with multiplicity\textup{)} vanishes, independently of the first argument.
			\item\label{i:pair-iii} In particular $K(u,u,u,u)=K(u,u,u,v)=0$, $K(u,u,v,v)=-2K(u,v,u,v)$ and $K(u,u,v,w)=-2K(u,v,u,w)$, and
			\[
			\dim V(\m)=\tbinom N2+N\tbinom{N-1}2+2\tbinom N4=\tfrac1{12}N^{2}(N^{2}-1),\qquad N=\dim\m.
			\]
			\item\label{i:pair-iv} $K$ is determined by the quartic polynomial $(X,P)\mapsto K(X,X,P,P)$.
			\item\label{i:pair-v} A $4$-linear form with the pair symmetries in~\eqref{eq:K2c} satisfies the cyclic identity if and only if $K(X,X,X,P)=0$ for all $X,P\in\m$.
		\end{enumerate}
	\end{lemma}
	
	\begin{proof}
		\phantomsection\label{pf:pair-i}(i) Assign $x=K(a,b,c,d)$, $y=K(a,c,b,d)$, $z=K(a,d,b,c)$, $x'=K(c,d,a,b)$, $y'=K(b,d,a,c)$, $z'=K(b,c,a,d)$. By the pair symmetries, the cyclic identity with first argument $a$, $b$, $c$, $d$ gives $x+y+z=0$, $x+y'+z'=0$, $y+z'+x'=0$, $z+y'+x'=0$. Hence $y+z=y'+z'$ and $y-z=y'-z'$, so $y=y'$, $z=z'$ and $x'=-(y+z)=x$. (ii) The pair containing $F_{a}$ runs through $\{a,b\},\{a,c\},\{a,d\}$. (iii) Apply \ref{i:pair-ii} to the multisets $\{u,u,u,u\}$, $\{u,u,u,v\}$, $\{u,u,v,v\}$, $\{u,u,v,w\}$; for four distinct indices there are three pairing values and one relation. (iv) follows from \ref{i:pair-i}--\ref{i:pair-iii} by polarisation. (v) If the cyclic identity holds, then putting $X=Y=Z$ gives $3K(P,X,X,X)=0$, and $K(X,X,X,P)=K(P,X,X,X)$ by \ref{i:pair-i}. Conversely, polarising $K(X,X,X,P)=0$ in $X$ gives $K(a,b,c,d)+K(a,c,b,d)+K(b,c,a,d)=0$ for all $a,b,c,d$. Writing this identity with $d$, $c$, $b$, $a$ in the last slot and using the pair symmetries, we obtain, in the notation of \hyperref[pf:pair-i]{(i)}, $x+y+z'=0$, $x+z+y'=0$, $y+z+x'=0$, $x'+y'+z'=0$. The first two give $y+z'=z+y'$ and the last two give $y'+z'=y+z$; hence $z'=z$ and $y'=y$; then $x=-y-z'=-y-z=x'$, and $x+y+z=0$ is the cyclic identity.
	\end{proof}
	
	\subsection{The algebraic lemmas}
	\label{ss:lemmas}
	
	We now collect three foundational lemmas from~\cite{MN2,MNN}, stated in the precise form required for our subsequent arguments. The first establishes the injectivity of $\Phi_{M}$ on compact irreducible symmetric spaces of non-constant curvature, thereby reducing the decomposability question to a comparison of dimensions. The second and third provide vanishing results for quadruples of vectors whose arguments commute in specific patterns.
	
	\begin{lemma}[Injectivity]\label{l:nosyz}
		Let $M$ be a compact, irreducible, simply connected Riemannian globally symmetric space of non-constant sectional curvature. Then $\Phi_{M}\colon\Sym^{2}\h^{*}\to\sT(\m)$ is injective. In particular,
		\[
		\dim\cD(\m)=\dim\Sym^{2}\h^{*}=\binom{\dim\h+1}{2}.
		\]
	\end{lemma}
	
	\begin{proof}
		This is~\cite[Lemma~1(i)]{MNN}, where it is derived from the characterisation in~\cite{EL} of the kernel of the map from quadratic forms in Killing vector fields to Killing two-tensors.
	\end{proof}

	\begin{lemma}[Four-element commuting vanishing; {\cite[Lemma~2]{MNN}}]\label{l:four}
		Let $M$ be an irreducible simply connected Riemannian globally symmetric space and $K\in\sT(\m)$. If $X_{1},X_{2},X_{3},X_{4}\in\m$ satisfy $[\Span(X_{1},X_{2}),\Span(X_{3},X_{4})]=0$, then $K(X_{1},X_{2},X_{3},X_{4})=0$.
	\end{lemma}
	
	\begin{proof}
		By~\cite[Theorem~3(c)]{MN2}, $K$ is the top-slot tensor of a quadratic Killing tensor field $\widetilde K$ on $M$, whose value in normal coordinates at $o$ is given by $\widetilde K(X,P)=K(X,X,P,P)$; in particular, $\widetilde K(0,P)=0$. Because $M$ lacks a flat factor,~\cite[Corollary~2]{MN2} implies that $\widetilde K(X,P)=0$, meaning $K(X,X,P,P)=0$, whenever $[X,P]=0$. Introducing real parameters, let $X=x_{1}X_{1}+x_{2}X_{2}$ and $P=p_{1}X_{3}+p_{2}X_{4}$. The commutation hypothesis ensures $[X,P]=0$ for all parameter values, so $K(X,X,P,P)$ vanishes identically as a polynomial in $(x_{1},x_{2},p_{1},p_{2})$. By the pair symmetries, the coefficient of $x_{1}x_{2}p_{1}p_{2}$ in this polynomial is $4K(X_{1},X_{2},X_{3},X_{4})$, which must therefore be zero.
	\end{proof}
	
	\begin{lemma}[Three-element commuting vanishing; {\cite[Lemma~3]{MNN}}]\label{t:E}
		Let $M$ be a compact irreducible simply connected Riemannian globally symmetric space and $K\in\sT(\m)$. Suppose $X_{1},X_{2},X_{3},X_{4}\in\m$ satisfy $[X_{3},X_{1}]=[X_{3},X_{2}]=0$. Then $K(X_{1},X_{2},X_{3},X_{4})=0$. By the pair symmetries in~\eqref{eq:K2c} and Lemma~\ref{l:pairings}\ref{i:pair-i}, the same conclusion holds whenever one of the four vectors commutes with both vectors of the opposite argument pair.
	\end{lemma}
	
	\begin{proof}
		This result is~\cite[Lemma~3]{MNN}, where it is established for every compact irreducible globally symmetric space by reducing, via a maximal abelian subspace of $\m$, to a verification on the dual root system.
	\end{proof}
	
	\begin{remark}\label{r:metric}
		The vanishing results in Lemmas~\ref{l:four} and~\ref{t:E} rely crucially on the \hyperref[eq:K22]{K22} identity. Consider the tensor
		\[
		K_{0}(X,Y,Z,W)=2\langle X,Y\rangle\langle Z,W\rangle-\langle X,Z\rangle\langle Y,W\rangle-\langle X,W\rangle\langle Y,Z\rangle.
		\]
		This tensor belongs to $\sT_{(3)}(\m)$ on every symmetric space (see~\cite[Section~3.2]{MNN}). Its pair symmetries are immediate, and its cyclic sum evaluates to $2S-S-S=0$, where $S=\sum_{\mathrm{cyc}}\langle P,X\rangle\langle Y,Z\rangle$. Furthermore, because $R(X,P)$ is skew-adjoint, the \hyperref[eq:K21]{K21} condition yields $L^{21}_{X,P}(K_{0})=-2\langle X,P\rangle\bigl(\langle X,R(X,P)P\rangle-\langle P,R(P,X)X\rangle\bigr)$, which is zero by the pair symmetry of the curvature tensor. If $\operatorname{rank}M\ge2$, however, $K_{0}$ violates the conclusions of both Lemmas~\ref{l:four} and~\ref{t:E}: for commuting orthogonal unit vectors $Y$ and $Z$, we have $K_{0}(Y,Y,Z,Z)=2$.
	\end{remark}
	
	\subsection{Lie triple systems and restriction}
	\label{ss:lts}
	
	The inductive strategy of this paper proceeds along totally geodesic submanifolds passing through $o$, which correspond to Lie triple systems in $\m$. These are subspaces $\m'\subseteq\m$ satisfying $[[\m',\m'],\m']\subseteq\m'$, or equivalently, $R(\m',\m')\m'\subseteq\m'$. For such an $\m'$, the subspace $[\m',\m']\subseteq\h$ forms a Lie subalgebra by the Jacobi identity, and $\exp(\m')\cdot o$ is a totally geodesic submanifold with symmetric pair $([\m',\m']\oplus\m',[\m',\m'])$~\cite[Ch.~IV, \S7]{Hel}. For any $4$-linear form $K$ on $\m$, we denote its restriction to $(\m')^{4}$ by $K|_{\m'}$.
	
	\begin{lemma}[Restriction]\label{l:restriction}
		Let $\m'\subseteq\m$ be a Lie triple system and $\h'\subseteq\h$ a subspace containing $[\m',\m']$. Then $K|_{\m'}\in\sT(\m')$ for every $K\in\sT(\m)$, where $\sT(\m')$ is formed with the curvature of $\exp(\m')\cdot o$, and
		\[
		K_{Q}|_{\m'}=K_{Q|_{\h'}}\qquad\text{for every }Q\in\Sym^{2}\h^{*}.
		\]
	\end{lemma}
	
	\begin{proof}
		The curvature tensor of the totally geodesic submanifold $\exp(\m')\cdot o$ at $o$ is simply the restriction of $R$, and the condition $R(\m',\m')\m'\subseteq\m'$ ensures that the identities~\eqref{eq:K2c}, \eqref{eq:K21}, and~\eqref{eq:K22} for $K$, when evaluated on arguments in $\m'$, coincide with the corresponding identities for $K|_{\m'}$. The second assertion holds because all Lie brackets in~\eqref{eq:KQ} with arguments in $\m'$ necessarily lie in $[\m',\m']\subseteq\h'$.
	\end{proof}
	
	\subsection{The residual decomposable dimension}
	\label{ss:Dnew}
	
	For inductive arguments relying on a single distinguished totally geodesic submanifold $M_{0}=\exp(\m_{0})\cdot o$ (referred to as a \emph{chart}), we employ the following framework. Let $\h_{0}=[\m_{0},\m_{0}]$ be the isotropy algebra of $M_{0}$. We decompose $\h=\h_{0}\oplus\h_{0}^{\perp}$ orthogonally with respect to $\langle\cdot,\cdot\rangle$, and define
	\[
	\Tnew(\m)=\Ker\rho,\quad\rho\colon\sT(\m)\to\sT(\m_{0}),\quad K\mapsto K|_{\m_{0}},\quad\Dnew(\m)=\cD(\m)\cap\Tnew(\m).
	\]
	
	Assume that the decomposability condition $\sT(\m_{0})=\cD(\m_{0})$ is already known. Then for every $K\in\sT(\m)$, its restriction satisfies $\rho(K)=K_{Q_{0}}$ for some $Q_{0}\in\Sym^{2}\h_{0}^{*}$. Let $\widetilde Q_{0}\in\Sym^{2}\h^{*}$ be the extension of $Q_{0}$ by zero on $\h_{0}^{\perp}$ (meaning $\widetilde Q_{0}(\eta+\zeta,\eta'+\zeta')=Q_{0}(\eta,\eta')$ for $\eta,\eta'\in\h_{0}$ and $\zeta,\zeta'\in\h_{0}^{\perp}$). By Lemma~\ref{l:restriction}, $K_{\widetilde Q_{0}}|_{\m_{0}}=K_{Q_{0}}$, which implies $K-K_{\widetilde Q_{0}}\in\Tnew(\m)$. This yields the decomposition
	\begin{equation}\label{eq:T-Tnew}
		\sT(\m)=\cD(\m)+\Tnew(\m).
	\end{equation}
	Consequently, $\sT(\m)=\cD(\m)$ if and only if $\Tnew(\m)=\Dnew(\m)$. Since $\Dnew(\m)\subseteq\Tnew(\m)$ by Lemma~\ref{l:KQ}, this equality holds if and only if $\dim\Tnew(\m)\le\dim\Dnew(\m)$.
	
	\begin{lemma}[Residual decomposable dimension]\label{l:Dnew-dim}
		In this setup, assume that both $M$ and $M_{0}$ are compact, irreducible, simply connected, and of non-constant curvature. Set $d_{0}=\dim\h_{0}$ and $d_{1}=\dim\h-d_{0}$. Then
		\[
		\dim\Dnew(\m)=d_{0}d_{1}+\binom{d_{1}+1}{2}=\binom{\dim\h+1}{2}-\binom{d_{0}+1}{2}.
		\]
	\end{lemma}
	
	\begin{proof}
		By Lemma~\ref{l:restriction}, $K_{Q}\in\Tnew(\m)$ if and only if $K_{Q|_{\h_{0}}}=0$ on $\m_{0}$. Applying Lemma~\ref{l:nosyz} to $M_{0}$, this occurs if and only if $Q|_{\h_{0}}=0$. Thus $\Dnew(\m)=\Phi_{M}(N)$, where $N\subseteq\Sym^{2}\h^{*}$ is the kernel of the restriction map $\Sym^{2}\h^{*}\to\Sym^{2}\h_{0}^{*}$. Relative to the orthogonal decomposition $\h=\h_{0}\oplus\h_{0}^{\perp}$, the forms in $N$ are precisely those whose only nonzero components lie in $\h_{0}\otimes\h_{0}^{\perp}$ and in $\Sym^{2}(\h_{0}^{\perp})^{*}$. This gives $\dim N=d_{0}d_{1}+\binom{d_{1}+1}{2}$. Because $\Phi_{M}$ is injective by Lemma~\ref{l:nosyz} applied to $M$, we conclude that $\dim\Dnew(\m)=\dim N$.
	\end{proof}

	\section{Gluing and reduction}
	\label{s:method-general}
	
	Throughout this section, we assume that $M$ is a compact, irreducible, simply connected symmetric space of non-constant curvature. We are given a family of totally geodesic submanifolds $M_{r}=\exp(\m_{r})\cdot o$ for $r\in R$, with corresponding isotropy algebras $\h_{r}$. We require that each intersection $\m_{r}\cap\m_{s}$ forms a Lie triple system, whose associated totally geodesic submanifold $M_{rs}$ has isotropy algebra $\h_{r}\cap\h_{s}$, and that all spaces $M_{r}$ and $M_{rs}$ are simply connected, irreducible, and of non-constant curvature. We define the subspaces
	\[
	\sT'(\m)=\{K\in\sT(\m):K|_{\m_{r}}=0\ \forall r\in R\},\qquad\cD'(\m)=\{K_{Q}:Q|_{\h_{r}}=0\ \forall r\in R\}.
	\]
	
	\begin{proposition}[Gluing]\label{p:gluing}
		Suppose that $\sT(\m_{r})=\cD(\m_{r})$ for every $r\in R$. Let $\cB\subseteq\h$ be a finite spanning set satisfying two conditions: first, $\cB\cap\h_{r}$ spans $\h_{r}$ for each $r$; second, every linear relation among the elements of $\cB$ can be expressed as a combination of relations $\sum c_{\beta}\beta=0$ such that, for any $\eta\in\cB$, there exists some $\h_{r}$ containing both $\eta$ and all $\beta$ for which $c_{\beta}\ne0$. Under these hypotheses, for every $K\in\sT(\m)$, there exists a quadratic form $Q\in\Sym^{2}\h^{*}$ such that $K-K_{Q}\in\sT'(\m)$.
	\end{proposition}
	
	\begin{proof}
		By Lemma~\ref{l:nosyz}, there is a unique form $Q^{r}$ such that $K|_{\m_{r}}=K_{Q^{r}}$. For $r\ne s$, we restrict to $\m_{r}\cap\m_{s}$ and apply Lemma~\ref{l:restriction} within both $M_{r}$ and $M_{s}$ to obtain $K_{Q^{r}|}=K_{Q^{s}|}$ on $M_{rs}$. Using Lemma~\ref{l:nosyz} once more, we deduce that $Q^{r}=Q^{s}$ on $\h_{r}\cap\h_{s}$. Let $F$ be the vector space with basis $\cB$, and let $\pi\colon F\to\h$ be the natural projection. We define a symmetric bilinear form $q$ on $F$ by setting $q(\eta_{1},\eta_{2})=Q^{r}(\eta_{1},\eta_{2})$ whenever $\eta_{1},\eta_{2}\in\h_{r}$ for some $r$ (a value independent of the choice of $r$), and $q(\eta_{1},\eta_{2})=0$ otherwise. Consider a relation $\rho=\sum c_{\beta}\beta$ as specified in the hypothesis, and take any $\eta\in\cB$. We can choose an index $r$ such that $\h_{r}$ contains both $\eta$ and the support of $\rho$; consequently, $q(\rho,\eta)=Q^{r}(\pi\rho,\eta)=0$. This implies that $q(\Ker\pi,F)=0$, so $q$ descends to a well-defined form $Q$ on $\h$. Because $\cB\cap\h_{r}$ spans $\h_{r}$, we have $Q|_{\h_{r}}=Q^{r}$, and Lemma~\ref{l:restriction} ensures that $K-K_{Q}\in\sT'(\m)$.
	\end{proof}
	
	When $R$ consists of a single element $r$, the proposition remains valid without any assumption on $\cB$, since one can simply extend $Q^{r}$ by zero on the orthogonal complement $\h_{r}^{\perp}$. This corresponds to the framework of Subsection~\ref{ss:Dnew}, where $\sT'(\m)=\Tnew(\m)$ and $\cD'(\m)=\Dnew(\m)$.
	
	\begin{proposition}[Reduction]\label{p:reduction}
		Assume the hypotheses of Proposition~\ref{p:gluing}. Then:
		\begin{enumerate}[label=\textup{(\roman*)},leftmargin=2em]
			\item\label{i:red-i} $\sT(\m)=\cD(\m)+\sT'(\m)$ and $\cD(\m)\cap\sT'(\m)=\cD'(\m)$; consequently, $\sT(\m)=\cD(\m)$ if and only if $\dim\sT'(\m)\le\dim\cD'(\m)$;
			\item\label{i:red-ii} if $\cB$ is a basis of $\h$ such that $\cB\cap\h_{r}$ is a basis of $\h_{r}$ for every $r$, then $\dim\cD'(\m)$ equals the number of unordered pairs $\{\eta_{a},\eta_{b}\}\subseteq\cB$ (with $a=b$ permitted) that are not contained in any single $\h_{r}$;
			\item\label{i:red-iii} if $R=\{r\}$, then $\dim\Dnew(\m)=d_{0}d_{1}+\binom{d_{1}+1}{2}$, where $d_{0}=\dim\h_{r}$ and $d_{1}=\dim\h-d_{0}$ \textup{(}Lemma~\ref{l:Dnew-dim}\textup{)}.
		\end{enumerate}
	\end{proposition}
	
	\begin{proof}
		(i) The first equality is precisely Proposition~\ref{p:gluing}. By Lemmas~\ref{l:restriction} and~\ref{l:nosyz}, $K_{Q}\in\sT'$ if and only if $K_{Q|_{\h_{r}}}=0$ for all $r$, which in turn holds if and only if $Q|_{\h_{r}}=0$ for all $r$. It follows that $\sT=\cD$ is equivalent to $\sT'\subseteq\cD$, and since $\cD'\subseteq\sT'$, this is equivalent to $\sT'=\cD'$. (ii), (iii) The forms satisfying $Q|_{\h_{r}}=0$ for all $r$ are parametrised by their values on the uncovered pairs in the first case, and by $\Sym^{2}\h^{*}$ modulo $\Sym^{2}\h_{r}^{*}$ in the second. In both instances, the injectivity of $\Phi_{M}$ yields the stated dimensions.
	\end{proof}
	
	\begin{proposition}[Quadruples]\label{p:quadruples}
		Let $\cB(\m)$ be a basis of $\m$, let $K'\in\sT'(\m)$, and let $u_{1},\dots,u_{4}\in\cB(\m)$.
		\begin{enumerate}[label=\textup{(\roman*)},leftmargin=2em]
			\item\label{i:quad-i} If $u_{1},\dots,u_{4}$ all lie in a common $\m_{r}$, then $K'(u_{1},u_{2},u_{3},u_{4})=0$.
			\item\label{i:quad-ii} If the vectors $u_{t}$ commute pairwise, or commute pairwise except for exactly one pair, then $K(u_{\sigma(1)},\dots,u_{\sigma(4)})=0$ for every $K\in\sT(\m)$ and every permutation $\sigma$.
		\end{enumerate}
	\end{proposition}
	
	\begin{proof}
		(i) This is immediate from the definition of $\sT'(\m)$. (ii) In the first scenario, the result follows directly from Lemma~\ref{l:four}. In the second scenario, let $\{u_{a},u_{b}\}$ denote the unique non-commuting pair, and let $u_{c}$ be one of the remaining two vectors. In any arrangement of the four vectors into two argument pairs, $u_{c}$ will commute with both vectors in the pair that does not contain it. Consequently, Lemma~\ref{t:E} applies.
	\end{proof}
	
	\section{Two classes of families and one argument}
	\label{s:umbrellas}
	
	Under the standing hypotheses of Section~\ref{s:method-general}, Propositions~\ref{p:gluing}--\ref{p:quadruples} apply to any compact, irreducible, simply connected symmetric space of non-constant curvature. To utilise these results for a specific family, one must provide a collection of totally geodesic submanifolds $M_{r}$, a spanning set of $\h$ adapted to them, and a basis of $\m$ possessing a suitable commutation property. In all five families under consideration, the submanifolds $M_{r}$ are constructed by deleting an index from a matrix model. Consequently, the abstract requirements translate into concrete statements concerning the number of indices involved in the basis elements. The five families naturally divide into two classes, corresponding to two distinct indexing schemes.
	
	\subsection{Families (I)--(III), Theorem~\ref{t:A}: deleting one index}
	In these families, $\g\subseteq\mathfrak{gl}(2n,\bc)$ and the $2n$ coordinates are organised into pairs $\{r,n+r\}$ for $r=0,\dots,n-1$. Removing the pair $\{r,n+r\}$ yields the submanifold $M_{r}$ with parameter $n-1$, while removing two pairs produces $M_{rs}$ with parameter $n-2$. We select bases $\cB(\m)$ and $\cB(\h)$ satisfying the following properties:
	\begin{enumerate}[label=\textup{(\arabic*)},leftmargin=2em]
		\item\label{i:P1} each basis element is supported on the rows and columns whose indices belong to $I\cup(n+I)$ for some set $I$ of at most two labels (referred to as its \emph{support}); for family~\hyperref[fam:II]{(II)}, this condition is satisfied by the chain Cartan basis introduced in Subsection~\ref{ss:AII};
		\item\label{i:P2} $\cB(\h)$ is linearly independent, and the elements of $\cB(\h)$ whose support avoids $r$ constitute a basis of $\h_{r}$; furthermore, every element of $\cB(\m)$ whose support avoids $r$ lies in $\m_{r}$;
		\item\label{i:P3} any two elements of $\cB(\m)$ with disjoint supports commute.
	\end{enumerate}
	
	Since two elements of $\cB(\h)$ involve at most four labels, and four elements of $\cB(\m)$ involve at most eight, we can draw several conclusions. For $n\ge5$, every pair from $\cB(\h)$ is contained in some common $\h_{r}$, which implies $\cD'(\m)=0$ via Proposition~\ref{p:reduction}\ref{i:red-ii}. For $n\ge9$, every quadruple from $\cB(\m)$ lies in a common $\m_{r}$. When $n\in\{7,8\}$, any quadruple whose supports collectively cover all labels must either have pairwise disjoint supports or exactly one intersecting pair; in either case, it is annihilated by property~\ref{i:P3} and Proposition~\ref{p:quadruples}\ref{i:quad-ii}. At $n=6$, a single configuration evades these arguments, see e.g. Theorem~\ref{t:single-step}; the cases $n\le5$ are settled at the end of Section~\ref{s:single}, by established results and the computations of Section~\ref{s:cert-single}.
	
	\subsection{Families (IV), (V), Theorem~\ref{t:B}: deleting rows and columns}
	In these families, the tangent space is given by $\m=\{X_{B}\}$ with $B\in\Mat_{\ell\times k}(\mathbb K)$, where $\mathbb K\in\{\bc,\bh\}$. Deleting row $a$ of $B$ yields $G_{k,\ell-1}$, while deleting column $i$ yields $G_{k-1,\ell}$. We choose a basis $\cB(\m)$ of $\m$ and a spanning set $\cB(\h)$ of $\h$ satisfying the following conditions:
	\begin{enumerate}[label=\textup{(\arabic*$'$)},leftmargin=2em]
		\item\label{i:P1p} each element of $\cB(\m)$ occupies exactly one row and one column; each element of $\cB(\h)$ involves at most two columns and no row, at most two rows and no column, or exactly one row and one column;
		\item\label{i:P2p} for each deleted row or column, the elements of $\cB(\h)$ that do not involve it span the isotropy algebra of the corresponding chart;
		\item\label{i:P3p} any two elements of $\cB(\m)$ that share neither a row nor a column commute.
	\end{enumerate}
	
	The crucial distinction from the first class is that every element of $\cB(\m)$ occupies \emph{exactly one} row. If we delete only rows, a pair from $\cB(\h)$ involves at most four rows, and a quadruple from $\cB(\m)$ involves at most four rows. Consequently, for $\ell\ge5$, both the gluing and the vanishing of $\sT'(\m)$ follow for every $k$ without requiring any commutation argument. When $\ell=4$, we delete both rows and columns simultaneously. A quadruple occupying all rows and all columns must have distinct rows, and property~\ref{i:P3p} combined with Proposition~\ref{p:quadruples}\ref{i:quad-ii} completes the inductive step for $k\in\{3,4\}$.
	
	Two specific features characterise this class. In family~\hyperref[fam:IV]{(IV)}, the spanning set of $\h=\mathfrak s(\ug(k)\oplus\ug(\ell))$ is subject to linear relations arising from the trace condition; each such relation involves two rows and two columns, and the hypothesis of Proposition~\ref{p:gluing} is verified through the same counting argument. In family~\hyperref[fam:V]{(V)}, deleting a column when $k=2$ produces the quaternionic projective space $\bh P^{\ell}$, on which decomposability fails for $\ell\ge3$. The induction is therefore structured so that rank-one quaternionic spaces appear exclusively as intersections $M_{rs}$, where only Lemma~\ref{l:nosyz} is invoked.
	
	\subsection{What is uniform}
	In both classes, the gluing argument relies solely on the totally geodesic submanifolds, the inclusions of the spanning sets, and the injectivity of $\Phi_{M_{rs}}$ on the intersections; the reduction step is identical; and the vanishing argument depends only on the commutation of basis elements with disjoint indices. In both classes, this commutation follows from the matrix identity $E_{ab}E_{cd}=\delta_{bc}E_{ad}$, in conjunction with Lemma~\ref{l:four} and Lemma~\ref{t:E}. The two classes differ merely in the counting of indices, which dictates the starting point of the induction. Below these thresholds, Proposition~\ref{p:reduction}\ref{i:red-i} reduces the problem to an exact rank computation with a precisely known target dimension, a task carried out in Sections~\ref{s:method}--\ref{s:cert-rowcol}.
	
	\section{The families with one deleted index}
	\label{s:single}
	
	\subsection{\texorpdfstring{$\SO(2n)/\U(n)$}{SO(2n)/U(n)}}
	\label{ss:SOU}
	Let $J=\left(\begin{smallmatrix}0&-I_{n}\\ I_{n}&0\end{smallmatrix}\right)$ and define $\U(n)=\{g\in\SO(2n):gJ=Jg\}$. The Lie algebras are given by
	\begin{align*}
		\h&=\Bigl\{\begin{pmatrix}L&N\\-N&L\end{pmatrix}:L\in\so(n),\ N\in\Sym_{n}(\br)\Bigr\}\cong\ug(n),\\
		\m&=\Bigl\{\begin{pmatrix}L&N\\N&-L\end{pmatrix}:L,N\in\so(n)\Bigr\},
	\end{align*}
	with $\dim\h=n^{2}$ and $\dim\m=n(n-1)$. The rank is $\lfloor n/2\rfloor$, and the restricted root system is $\mathrm C_{n/2}$ for even $n$ and $\mathrm{BC}_{(n-1)/2}$ for odd $n$~\cite[Ch.~X]{Hel}. The basis $\cB(\m)$ comprises the elements
	\[
	C_{ij}=e_{i}\wedge e_{j}-e_{n+i}\wedge e_{n+j},\qquad C'_{ij}=e_{i}\wedge e_{n+j}-e_{j}\wedge e_{n+i},\qquad0\le i<j\le n-1,
	\]
	all of which have support $\{i,j\}$. The basis $\cB(\h)$ consists of the elements with $(L,N)=(e_{i}\wedge e_{j},0)$ or $(0,E_{ij}+E_{ji})$ for $i<j$ (support $\{i,j\}$), together with those with $(L,N)=(0,E_{ii})$ (support $\{i\}$). Removing the coordinates $r$ and $n+r$ leaves the $J$-stable subalgebra $\so(2n-2)$, which admits the Cartan decomposition $\h_{r}\oplus\m_{r}$, yielding the symmetric space $M_{r}=\SO(2n-2)/\U(n-1)$. The basis elements that avoid $r$ form bases for $\h_{r}$ and $\m_{r}$. Furthermore, elements with disjoint supports are linear combinations of $e_{a}\wedge e_{b}$ and $e_{c}\wedge e_{d}$ with $\{a,b\}\cap\{c,d\}=\varnothing$, and therefore commute. Thus, properties~\ref{i:P1}--\ref{i:P3} are satisfied.
	
	\subsection{\texorpdfstring{$\SU(2n)/\Sp(n)$}{SU(2n)/Sp(n)}}
	\label{ss:AII}
	Let $J_{n}=\left(\begin{smallmatrix}0&-I_{n}\\ I_{n}&0\end{smallmatrix}\right)$ and define $\spg(n)=\{X\in\su(2n):X^{T}J_{n}+J_{n}X=0\}$. The corresponding subspaces are
	\begin{align*}
		\h&=\Bigl\{\begin{pmatrix}a&b\\-\bar b&\bar a\end{pmatrix}:a\in\ug(n),\ b\in\Sym_{n}(\bc)\Bigr\},\\
		\m&=\Bigl\{X_{a,b}=\begin{pmatrix}a&b\\\bar b&-\bar a\end{pmatrix}:a\in\su(n),\ b\in\Skew_{n}(\bc)\Bigr\},
	\end{align*}
	with $\dim\h=n(2n+1)$ and $\dim\m=(n-1)(2n+1)$. The rank is $n-1$, and the restricted root system is $\mathrm A_{n-1}$ with multiplicities $4$. The basis $\cB(\m)$ consists of $X_{a,0}$ for $a\in\{E_{ij}-E_{ji},\ \ir(E_{ij}+E_{ji})\}$ and $X_{0,b}$ for $b\in\{E_{ij}-E_{ji},\ \ir(E_{ij}-E_{ji})\}$ with $i<j$, all possessing support $\{i,j\}$, along with $n-1$ elements $X_{a,0}$ for $a\in\ir\,\mathfrak t$, where $\mathfrak t$ is the space of real traceless diagonal $n\times n$ matrices, that span the Cartan part. We employ two choices for the Cartan part:
	\begin{itemize}[leftmargin=2em]
		\item the \emph{nested} elements $a=\ir\diag(1,\dots,1,-r,0,\dots,0)$ for $1\le r\le n-1$, which have support $\{0,\dots,r\}$, are mutually orthogonal, and are adapted to the chart obtained by deleting the last label;
		\item the \emph{chain} elements $a=\ir(E_{r-1,r-1}-E_{rr})$ for $1\le r\le n-1$, which have support $\{r-1,r\}$.
	\end{itemize}
	
	Under either choice, every element of $\cB(\m)$ whose support avoids $r$ lies in $\m_{r}$, the tangent space of $M_{r}=\SU(2n-2)/\Sp(n-1)$. The basis $\cB(\h)$ comprises $\diag(a,\bar a)$ for $a\in\{E_{ij}-E_{ji},\ \ir(E_{ij}+E_{ji}),\ \ir E_{ii}\}$ and $\left(\begin{smallmatrix}0&b\\-\bar b&0\end{smallmatrix}\right)$ for $b\in\{E_{ij}+E_{ji},\ \ir(E_{ij}+E_{ji}),\ E_{ii},\ \ir E_{ii}\}$. Because the diagonal elements carry only a single label, the elements avoiding $r$ form a basis of $\h_{r}$. Property~\ref{i:P3} holds because the blocks of the product of two elements with disjoint supports consist of sums of products $E_{r_{1}s_{1}}E_{r_{2}s_{2}}=0$.
	
	\begin{remark}\label{r:AII-span}
		For $0<r<n-1$, the elements of $\cB(\m)$ that avoid $r$ fail to span $\m_{r}$ under either Cartan basis, as they miss at least one direction within the Cartan part of $\m_{r}$. All subsequent arguments rely solely on the fact that these elements \emph{lie in} $\m_{r}$. However, for the nested basis with $r=n-1$, they do span $\m_{r}$, which explains why the single-chart certificates delete the last label.
	\end{remark}
	
	\subsection{\texorpdfstring{$\Sp(n)/\U(n)$}{Sp(n)/U(n)}}
	\label{ss:CI}
	In the realisation $\spg(n)=\{\left(\begin{smallmatrix}X&Y\\-\bar Y&\bar X\end{smallmatrix}\right):X\in\ug(n),\ Y=Y^{T}\}$, the involution is given by conjugation by $\diag(I_{n},-I_{n})$. This yields $\h=\{\diag(X,\bar X)\}$ and $\m=\{X_{Y}=\left(\begin{smallmatrix}0&Y\\-\bar Y&0\end{smallmatrix}\right):Y\in\Sym_{n}(\bc)\}$, with $\dim\h=n^{2}$ and $\dim\m=n(n+1)$. The rank is $n$, and the restricted root system is $\mathrm C_{n}$. The basis $\cB(\m)$ consists of $X_{Y}$ for $Y\in\{E_{ij}+E_{ji},\ \ir(E_{ij}+E_{ji})\}$ (support $\{i,j\}$) and $Y\in\{E_{ii},\ \ir E_{ii}\}$ (support $\{i\}$), while $\cB(\h)$ comprises $\diag(X,\bar X)$ with $X$ drawn from the standard basis of $\ug(n)$. The elements avoiding $r$ form bases of $\m_{r}$ and $\h_{r}$ for the submanifold $M_{r}=\Sp(n-1)/\U(n-1)$. Property~\ref{i:P3} follows from the explicit bracket $[X_{Y_{1}},X_{Y_{2}}]=\diag(Y_{2}\bar Y_{1}-Y_{1}\bar Y_{2},\ \bar Y_{2}Y_{1}-\bar Y_{1}Y_{2})$.
	
	\subsection{The induction}
	\label{ss:single-induction}
	
	Let $M_{n}$ denote the member with parameter $n$ in family~\hyperref[fam:I]{(I)}, \hyperref[fam:II]{(II)}, or~\hyperref[fam:III]{(III)}.
	
	\begin{theorem}\label{t:single-step}
		Let $n\ge6$. If $\sT=\cD$ on $M_{n-1}$, then $\sT=\cD$ on $M_{n}$.
	\end{theorem}
	
	\begin{proof}
		For family \hyperref[fam:II]{(II)} we use the chain Cartan basis, so that every element of $\cB(\m)$ has support of size at most two, as required in~\ref{i:P1} of Section~\ref{s:umbrellas}. Take $R=\{0,\dots,n-1\}$. The spaces $M_{n-1}$ and $M_{n-2}$ have rank at least $2$, hence non-constant curvature. By Proposition~\ref{p:gluing} and Proposition~\ref{p:reduction}\ref{i:red-ii}, with $\cD'(\m)=0$ since $n\ge5$, it suffices to prove $\sT'(\m)=0$. Let $K'\in\sT'(\m)$ and $u_{1},\dots,u_{4}\in\cB(\m)$, let $S$ be the union of their supports and $c$ the sum of the sizes of the supports. If $S\ne\{0,\dots,n-1\}$, the $u_{t}$ lie in a common $\m_{r}$ and $K'(u_{1},\dots,u_{4})=0$; since $|S|\le c\le8$ this settles $n\ge9$. If $n=8=|S|$, then $c=8$ and the supports are pairwise disjoint. If $n=7=|S|$, then either $c=7$ and the supports are pairwise disjoint, or $c=8$ and exactly one label is shared, by exactly one pair. In each case \ref{i:P3} and Proposition~\ref{p:quadruples}\ref{i:quad-ii} give $K'(u_{\sigma(1)},\dots,u_{\sigma(4)})=0$ for all $\sigma$, so $K'=0$. 
		
		Now consider the case $n=6$. By the preceding analysis, we may assume that the union of the supports $S$ contains all six labels, which we relabel as $1,\dots,6$. If any vector $u_{t}$ has a support disjoint from those of both vectors in the opposite argument pair, it commutes with both by property~\ref{i:P3}, and Lemma~\ref{t:E} immediately yields $K'(u_{1},u_{2},u_{3},u_{4})=0$. For each label $r$, let $\mu_{r}\ge1$ denote the number of the four supports containing $r$. The total number of excess label occurrences is $\sum_{r}(\mu_{r}-1)=c-6\le2$. If $\mu_{r}=3$ for some $r$, every other label appears in exactly one support, meaning the support lacking $r$ is disjoint from the remaining three. Otherwise, at most two labels appear in two supports, and no label appears more than twice, so at most two pairs of supports intersect. Consequently, $K'(u_{1},u_{2},u_{3},u_{4})\ne0$ can occur only if exactly two pairs of supports intersect, sharing no common vector, with each pair consisting of one vector from each argument group. This forces $c=8$, implying every support contains exactly two labels. After possibly exchanging $u_{3}$ and $u_{4}$ (which leaves $K'$ unchanged), the supports of $u_{1}$ and $u_{3}$ share exactly one label, as do those of $u_{2}$ and $u_{4}$, while all other pairs of supports are disjoint. A suitable permutation of the labels maps these supports to $\{1,2\}$, $\{3,6\}$, $\{1,5\}$, and $\{3,4\}$, respectively. We now demonstrate that the problem is invariant under such permutations.
		
		We identify $\mathfrak{gl}(12,\bc)$ with $\mathfrak{gl}(2,\bc)\otimes\mathfrak{gl}(6,\bc)$ via the Kronecker product, so that $A\otimes Y$ represents the block matrix with blocks $A_{\alpha\beta}Y$ for $\alpha,\beta\in\{1,2\}$. The label of a row or column is defined as its index within the $\mathfrak{gl}(6,\bc)$ factor. The \emph{support} of an arbitrary matrix is the set of labels corresponding to the rows and columns containing a nonzero entry; for elements of $\cB(\m)$, this aligns with definition~\ref{i:P1}. Matrices with disjoint supports multiply to zero, and any element of $\m$ whose support avoids $r$ belongs to $\m_{r}$. Examining the bases in Subsections~\ref{ss:SOU}--\ref{ss:CI} reveals that every element of $\cB(\m)$ with support $\{i,j\}$, where $i\ne j$, excluding the Cartan elements for $\SU(12)/\Sp(6)$, takes the form
		\[
		\pm A\otimes(E_{ij}+sE_{ji}),\qquad A\in\mathfrak{gl}(2,\bc),\quad A^{2}=\pm I_{2},\quad s\in\{1,-1\}.
		\]
		Here, the pair $(A,s)$ depends solely on the formula defining the element, not on the specific labels $\{i,j\}$; for example, $X_{E_{ij}+E_{ji}}=\left(\begin{smallmatrix}0&1\\-1&0\end{smallmatrix}\right)\otimes(E_{ij}+E_{ji})$ in the case of $\Sp(6)/\U(6)$. We refer to such elements as \emph{off-diagonal} and the occurring pairs $(A,s)$ as \emph{types}; for every type and all distinct labels $i,j$, the matrix $A\otimes(E_{ij}+sE_{ji})$ lies in $\m$. The Cartan elements for $\SU(12)/\Sp(6)$ are given by
		\[
		D_{ij}=X_{\ir(E_{ii}-E_{jj}),0}=\ir I_{2}\otimes(E_{ii}-E_{jj}),
		\]
		which also have support $\{i,j\}$. Let $\Pi$ denote the permutation matrix for a permutation $\pi$ of the labels, satisfying $\Pi E_{ij}\Pi^{-1}=E_{\pi(i)\pi(j)}$. The matrix $g=I_{2}\otimes\Pi=\diag(\Pi,\Pi)$ belongs to the isotropy group of each model for $\SO(12)/\U(6)$, $\SU(12)/\Sp(6)$, and $\Sp(6)/\U(6)$: it commutes with $J$, satisfies $g^{T}J_{6}g=J_{6}$, and takes the form $\diag(X,\bar X)$ with $X\in\U(6)$, respectively. Thus, $\Ad(g)$ is an automorphism of $\g$ that preserves $\h$, $\m$, and consequently the curvature tensor. It follows that the map $K\mapsto K\circ(\Ad(g)^{-1}\times\dots\times\Ad(g)^{-1})$ preserves $\sT(\m)$ and, because $\Ad(g)\m_{r}=\m_{\pi(r)}$, also $\sT'(\m)$. Furthermore, $\Ad(g)$ maps $A\otimes(E_{ij}+sE_{ji})$ to $A\otimes(E_{\pi(i)\pi(j)}+sE_{\pi(j)\pi(i)})$ and $D_{ij}$ to $D_{\pi(i)\pi(j)}$. Since $K'$ is multilinear, these signs do not affect whether a value vanishes, and it therefore suffices to prove that
		\[
		\kappa=K'(u_{12},u_{36},u_{15},u_{34})=0\qquad\text{for all }K'\in\sT'(\m),
		\]
		where each $u_{ij}$ is either $A\otimes(E_{ij}+sE_{ji})$ for some type $(A,s)$ or, in the case of $\SU(12)/\Sp(6)$, $D_{ij}$.
		
		\emph{Diagonal entries.} Suppose first that, for $\SU(12)/\Sp(6)$, some $u_{ij}$ is of the form $D_{ij}$. Depending on whether it is the first, second, third, or fourth argument of $\kappa$, we decompose it as
		\[
		D_{12}=D_{13}-D_{23},\qquad D_{36}=D_{31}-D_{61},\qquad D_{15}=D_{13}-D_{53},\qquad D_{34}=D_{31}-D_{41},
		\]
		respectively, splitting $\kappa$ into two corresponding terms. In the first term, the supports of all four arguments avoid the label $2$, $6$, $5$, or $4$, respectively. Consequently, the arguments lie in $\m_{2}$, $\m_{6}$, $\m_{5}$, or $\m_{4}$, respectively, and the term vanishes because $K'\in\sT'(\m)$. In the second term, the remaining argument ($u_{15}$, $u_{34}$, $u_{12}$, or $u_{36}$, respectively) has a support disjoint from those of both arguments in the opposite pair. It therefore commutes with them, and the term vanishes by Lemma~\ref{t:E}. Because this reasoning relies solely on the supports of the other three arguments, it remains valid even if several of them are of the form $D_{ij}$. Thus, $\kappa=0$ in this scenario.
		
		\emph{Off-diagonal entries.} It remains to address the case where no $u_{ij}$ is of the form $D_{ij}$. For distinct labels $i,j$, define $\mathfrak l_{ij}=\mathfrak{gl}(2,\bc)\otimes\Span_{\bc}(E_{ij},E_{ji})$, ensuring that $u_{ij}\in\mathfrak l_{ij}$. Using the multiplication rule $E_{pq}E_{p'q'}=\delta_{qp'}E_{pq'}$ in $\mathfrak{gl}(6,\bc)$, we obtain the bracket relations
		\begin{equation}\label{eq:n6-brackets}
			[\mathfrak l_{ij},\mathfrak l_{kl}]=0\ \text{ if }\{i,j\}\cap\{k,l\}=\varnothing,\qquad[\mathfrak l_{ij},\mathfrak l_{ik}]\subseteq\mathfrak l_{jk}\ \text{ if }i,j,k\text{ are distinct}.
		\end{equation}
		Let $u_{36}=A\otimes(E_{36}+sE_{63})$ and $u_{15}=B\otimes(E_{15}+tE_{51})$, with types $(A,s)$ and $(B,t)$, and set $B^{2}=\lambda I_{2}$ for $\lambda\in\{1,-1\}$. The matrices $u_{13}=A\otimes(E_{13}+sE_{31})$ and $u_{56}=B\otimes(E_{56}+tE_{65})$ belong to $\m$. Since $s^{2}=t^{2}=1$, their brackets evaluate to
		\[
		[u_{13},u_{15}]=sAB\otimes E_{35}-tBA\otimes E_{53},\qquad[[u_{13},u_{15}],u_{56}]=s\lambda A\otimes(E_{36}+sE_{63})=s\lambda\,u_{36}.
		\]
		In light of~\eqref{eq:curv}, this yields $R(u_{13},u_{15})u_{56}=\varepsilon u_{36}$, where $\varepsilon=-s\lambda\in\{1,-1\}$.
		
		We now substitute
		\[
		X=x_{1}u_{12}+x_{2}u_{15}+x_{3}u_{56},\qquad P=p_{1}u_{34}+p_{2}u_{13}+p_{3}u_{15},\qquad x_{i},p_{i}\in\br,
		\]
		into the identity~\eqref{eq:K21}; this mirrors the substitution employed for $n=6$ in~\cite{MNN}, albeit with the roles of $X$ and $P$ reversed. Because $K'\in\sT(\m)$, the coefficient $\Lambda$ of $x_{1}x_{2}x_{3}p_{1}p_{2}p_{3}$ in $L^{21}_{X,P}(K')$ must vanish. According to~\eqref{eq:n6-brackets}, and noting that $[u_{15},u_{15}]=0$, the only potentially nonzero brackets between a component of $X$ and a component of $P$ are $[u_{12},u_{13}]$, $[u_{12},u_{15}]$, $[u_{15},u_{13}]$, and $[u_{56},u_{15}]$, which reside in $\mathfrak l_{23}$, $\mathfrak l_{25}$, $\mathfrak l_{35}$, and $\mathfrak l_{16}$, respectively. Expanding $L^{21}_{X,P}(K')$ via~\eqref{eq:curv} and the pair symmetries, and discarding terms containing brackets that vanish by~\eqref{eq:n6-brackets}, we arrive at
		\begin{align*}
			\tfrac12\Lambda={}&K'\bigl(u_{34},u_{15},u_{12},[[u_{13},u_{15}],u_{56}]\bigr)\\
			&-K'\bigl(u_{15},u_{56},u_{15},[[u_{12},u_{13}],u_{34}]\bigr)-K'\bigl(u_{12},u_{56},u_{15},[[u_{15},u_{13}],u_{34}]\bigr)\\
			&-K'\bigl(u_{12},u_{56},u_{34},[[u_{15},u_{13}],u_{15}]\bigr)+K'\bigl(u_{34},u_{13},u_{56},[[u_{15},u_{12}],u_{15}]\bigr)\\
			&-K'\bigl(u_{12},u_{15},u_{34},[[u_{56},u_{15}],u_{13}]\bigr)+K'\bigl(u_{34},u_{13},u_{12},[[u_{15},u_{56}],u_{15}]\bigr)\\
			&+K'\bigl(u_{34},u_{13},u_{15},[[u_{15},u_{12}],u_{56}]+[[u_{15},u_{56}],u_{12}]\bigr).
		\end{align*}
		By~\eqref{eq:n6-brackets}, the final arguments of the two terms in the second line belong to $\m\cap\mathfrak l_{24}$ and $\m\cap\mathfrak l_{45}$; consequently, all arguments in these terms have supports avoiding the label $3$. They therefore lie in $\m_{3}$, and the terms vanish because $K'\in\sT'(\m)$. Invoking~\eqref{eq:n6-brackets} once more, we observe that in each term of the last three lines, one argument commutes with both arguments of the opposite pair: specifically, $u_{56}$ in both terms of the third line; $u_{12}$ and the final argument (an element of $\mathfrak l_{56}$) in the fourth line; and the final argument (an element of $\mathfrak l_{26}$) in the fifth line. These terms vanish by Lemma~\ref{t:E}. Finally, applying the pair symmetries and Lemma~\ref{l:pairings}\ref{i:pair-i}, the first term simplifies to $s\lambda K'(u_{12},u_{36},u_{15},u_{34})=-\varepsilon\kappa$. We conclude that $0=\tfrac12\Lambda=-\varepsilon\kappa$, which forces $\kappa=0$. As a result, $K'$ vanishes on all quadruples from $\cB(\m)$, establishing that $K'=0$ for $n=6$.
		
	\end{proof}

	By virtue of Theorem~\ref{t:single-step}, the proof of Theorem~\ref{t:A} reduces to establishing $\sT=\cD$ on $M_{n}$ for $n\le5$ within each family. Several of these low-dimensional instances are resolved by existing literature:
	\begin{enumerate}[label=\textup{(\Roman*)},leftmargin=2.5em]
		\item $\SO(2n)/\U(n)$: For $n=1$, the space is a point. For $n=2$ and $n=3$, the space is isometric, up to scaling, to $S^{2}$~\cite{Tho,Tak} and to $\bc P^{3}$~\cite{East,ST2}, \cite[Theorem~2]{DN}, respectively. For $n=4$, the symmetric pairs $(\so(8),\ug(4))$ and $(\so(8),\so(2)\oplus\so(6))$ are isomorphic via a triality automorphism of $\so(8)$. Consequently, $\SO(8)/\U(4)$ is isometric, up to scaling, to the real Grassmannian $\SO(8)/(\SO(2)\times\SO(6))$, and the result follows from~\cite[Theorem~1]{NN}.
		\item $\SU(2n)/\Sp(n)$: The space is a point for $n=1$. For $n=2$, the symmetric pairs $(\su(4),\spg(2))$ and $(\so(6),\so(5))$ are isomorphic, so $\SU(4)/\Sp(2)$ is isometric, up to scaling, to the round sphere $S^{5}$~\cite{Tho,Tak}. For $n=3$, the decomposability of all quadratic Killing tensor fields on $\SU(6)/\Sp(3)$ is established in~\cite[\S4.6]{EL}.
		\item $\Sp(n)/\U(n)$: The case $n=1$ yields $S^{2}$~\cite{Tho,Tak}. For $n=2$, the symmetric pairs $(\spg(2),\ug(2))$ and $(\so(5),\so(2)\oplus\so(3))$ are isomorphic, implying that $\Sp(2)/\U(2)$ is isometric, up to scaling, to the real Grassmannian $\SO(5)/(\SO(2)\times\SO(3))$; this case is therefore resolved by~\cite[Theorem~1]{NN}.
	\end{enumerate}
	The remaining six base cases are resolved through the exact computational certificates detailed in Section~\ref{s:cert-single}:
	\begin{gather*}
		\SO(10)/\U(5),\qquad\SU(8)/\Sp(4),\qquad\SU(10)/\Sp(5),\\
		\Sp(3)/\U(3),\qquad\Sp(4)/\U(4),\qquad\Sp(5)/\U(5).
	\end{gather*}

	\section{The families with deleted rows and columns}
	\label{s:rowcol}
	
	\subsection{Complex Grassmannians}
	\label{ss:GC}
	Let $\g=\su(k+\ell)$. In block form with sizes $k$ and $\ell$, we have
	\begin{align*}
		\h&=\Bigl\{\begin{pmatrix}A&0\\0&D\end{pmatrix}:A\in\ug(k),\ D\in\ug(\ell),\ \tr A+\tr D=0\Bigr\},\\
		\m&=\Bigl\{X_{B}=\begin{pmatrix}0&-B^{*}\\B&0\end{pmatrix}:B\in\Mat_{\ell\times k}(\bc)\Bigr\},
	\end{align*}
	with $\dim\h=k^{2}+\ell^{2}-1$ and $\dim\m=2k\ell$. The rank is $\min(k,\ell)$, and $G^{\bc}_{k,\ell}\cong G^{\bc}_{\ell,k}$. The basis $\cB(\m)$ consists of $X_{E_{ai}}$ and $X_{\ir E_{ai}}$, each occupying row $a$ and column $i$. The spanning set $\cB=\cB(\h)$ of $\h$ contains the off-diagonal elements $\diag(E_{ij}-E_{ji},0)$ and $\diag(\ir(E_{ij}+E_{ji}),0)$ (columns $i,j$), the elements $\diag(0,E_{ab}-E_{ba})$ and $\diag(0,\ir(E_{ab}+E_{ba}))$ (rows $a,b$), and $H_{ia}=\diag(\ir E_{ii},-\ir E_{aa})$ (column $i$, row $a$). Deleting row $a$ corresponds to removing the coordinate $k+a$ from $\bc^{k+\ell}$; the matrices supported on the remaining coordinates form $\su(k+\ell-1)$ with Cartan decomposition $\h_{a}\oplus\m_{a}$, which is the symmetric pair for $G^{\bc}_{k,\ell-1}$. The same applies to column deletions. If $B_{1}=cE_{ai}$ and $B_{2}=c'E_{bj}$ with $a\ne b$ and $i\ne j$, the bracket $[X_{B_{1}},X_{B_{2}}]=\diag(B_{2}^{*}B_{1}-B_{1}^{*}B_{2},\ B_{2}B_{1}^{*}-B_{1}B_{2}^{*})$ vanishes.
	
	\begin{lemma}\label{l:rect}
		The set $\cB$ spans $\h$, and the space of linear relations among its elements is spanned by the rectangle relations $H_{ia}-H_{i'a}-H_{ia'}+H_{i'a'}=0$, each of which involves two rows and two columns.
	\end{lemma}
	
	\begin{proof}
		The off-diagonal elements are linearly independent and span the off-diagonal part of $\h$, which is complementary to the diagonal part. The condition $\sum c_{ia}H_{ia}=0$ holds if and only if all row and column sums of the matrix $(c_{ia})$ vanish; this space is spanned by the rectangle matrices, while the elements $H_{ia}$ span the diagonal part of $\h$.
	\end{proof}
	
	\subsection{Quaternionic Grassmannians}
	\label{ss:GH}
	We realise $\spg(m)$ using quaternionic skew-Hermitian matrices, where $m=k+\ell$. Thus, $\h=\{\diag(A,D):A\in\spg(k),\ D\in\spg(\ell)\}$ and $\m=\{X_{B}:B\in\Mat_{\ell\times k}(\bh)\}$, with $\dim\h=k(2k+1)+\ell(2\ell+1)$ and $\dim\m=4k\ell$. The rank is $\min(k,\ell)$. The basis $\cB(\m)$ consists of $X_{qE_{ai}}$ for $q\in\{1,\ir,\jr,\kr\}$. The set $\cB(\h)$ is the union of the standard bases of $\spg(k)$ and $\spg(\ell)$ (namely, $E_{rs}-E_{sr}$, $q(E_{rs}+E_{sr})$, and $qE_{rr}$ for $q\in\{\ir,\jr,\kr\}$), which forms a basis of $\h$ because it is the union of bases for the two summands. Row and column deletions yield $G^{\bh}_{k,\ell-1}$ and $G^{\bh}_{k-1,\ell}$ exactly as in the complex case, and property~\ref{i:P3p} is verified by the identical matrix computation.
	
	\subsection{The induction}
	\label{ss:rowcol-induction}
	
	Let $G_{k,\ell}$ denote either $G^{\bc}_{k,\ell}$ or $G^{\bh}_{k,\ell}$.
	
	\begin{theorem}[Row step]\label{t:row-step}
		Let $k\ge2$ and $\ell\ge5$. If $\sT=\cD$ on $G_{k,\ell-1}$, then $\sT=\cD$ on $G_{k,\ell}$.
	\end{theorem}
	
	\begin{proof}
		Let $R$ be the set of rows. The charts $G_{k,\ell-1}$ and the intersections $G_{k,\ell-2}$ have rank at least $2$. A pair from $\cB$ involves at most four rows, and a rectangle relation combined with any $\eta\in\cB$ involves at most four rows. Since $\ell\ge5$, the hypotheses of Proposition~\ref{p:gluing} are satisfied, and every pair is covered. A quadruple from $\cB(\m)$ occupies at most four rows and therefore lies in a common $\m_{a}$. Consequently, $\sT'(\m)=0=\cD'(\m)$.
	\end{proof}
	
	\begin{theorem}[Combined step]\label{t:combined-step}
		Let $k\in\{3,4\}$. If $\sT=\cD$ on $G_{k,3}$ and $G_{k-1,4}$, then $\sT=\cD$ on $G_{k,4}$.
	\end{theorem}
	
	\begin{proof}
		Let $R$ consist of the four rows and the $k$ columns. The charts are $G_{k,3}$ and $G_{k-1,4}$; the intersections are $G_{k,2}$, $G_{k-1,3}$, and $G_{k-2,4}$, all of which possess non-constant curvature (note that $G_{1,4}$ is either $\bc P^{4}$ or $\bh P^{4}$). Two elements of $\cB$ involving at most three rows lie in a common $\h_{a}$; two elements involving all four rows involve no column and thus lie in every $\h_{i}$. In the complex case, a rectangle relation with rows $a,a'$ and columns $i,i'$, together with $\eta\in\cB$, either involves at most three rows, or $\eta$ involves the two remaining rows and no column. In the latter case, since $k\ge3$, there exists a column $j\notin\{i,i'\}$ that is avoided. Hence Proposition~\ref{p:gluing} applies. Moreover, every pair from $\cB$ lies in a common $\h_{r}$ and $\cB$ spans $\h$, so every $Q\in\Sym^{2}\h^{*}$ with $Q|_{\h_{r}}=0$ for all $r$ vanishes; thus $\cD'(\m)=0$. If $u_{1},\dots,u_{4}\in\cB(\m)$ do not lie in a common $\m_{r}$, they must occupy all rows and all columns, meaning their rows are distinct. For $k=4$, their columns are also distinct, so all six pairs commute. For $k=3$, exactly two of them share a column, and all other pairs commute. In either case, Proposition~\ref{p:quadruples}\ref{i:quad-ii} implies $\sT'(\m)=0$.
	\end{proof}
	
	\begin{theorem}\label{t:two-reduction}
		In each of the families \textup{\hyperref[fam:IV]{(IV)}} and \textup{\hyperref[fam:V]{(V)}}: if $\sT=\cD$ on $G_{2,2}$, $G_{2,3}$, $G_{2,4}$, and $G_{3,3}$, then $\sT=\cD$ on every $G_{k,\ell}$ with $k,\ell\ge2$.
	\end{theorem}
	
	\begin{proof}
		Since $G_{k,\ell}\cong G_{\ell,k}$, we may assume $2\le k\le\ell$ and proceed by induction on $k+\ell$. The case $(3,4)$ follows from Theorem~\ref{t:combined-step} using $G_{3,3}$ and $G_{2,4}$; the case $(4,4)$ follows using $G_{4,3}\cong G_{3,4}$ and $G_{3,4}$; and for $\ell\ge5$, we apply Theorem~\ref{t:row-step}.
	\end{proof}
	
	In family~\hyperref[fam:V]{(V)}, no step requires decomposability on a rank-one space: rows are deleted only when $k\ge2$, and columns only when $k\ge3$. The space $\bh P^{4}$ appears solely as an intersection at $(3,4)$, where only Lemma~\ref{l:nosyz} is invoked.

\section{Exact computational verification}
\label{s:method}

This section outlines the unified methodology underlying the computational certificates presented in Sections~\ref{s:cert-single} and~\ref{s:cert-rowcol}. Each certificate is designed to establish one of the following equalities:
\[
\sT(\m)=\cD(\m),\qquad\Tnew(\m)=\Dnew(\m),\qquad\sT'(\m)=\cD'(\m),
\]
depending on whether the reduction involves no totally geodesic submanifold, a single chart (Subsection~\ref{ss:Dnew}), or a family of charts (Section~\ref{s:method-general}). When combined with the inductive hypothesis that the chosen charts are decomposable, each equality implies $\sT(\m)=\cD(\m)$ via Proposition~\ref{p:reduction}\ref{i:red-i}. We denote the relevant pair of spaces by $\sT_{*}$ and $\cD_{*}$, and set $d_{*}=\dim\cD_{*}$. Prior to any computation, the value of $d_{*}$ is determined exactly through Lemma~\ref{l:nosyz} and Proposition~\ref{p:reduction}, and the inclusion $\cD_{*}\subseteq\sT_{*}$ is guaranteed by Lemma~\ref{l:KQ} and Proposition~\ref{p:reduction}\ref{i:red-i}. 

\subsection{Coordinates}
\label{ss:m-coords}
Fix a basis $\cB(\m)=\{F_{u}\}_{u=0}^{N-1}$ and adopt the shorthand $K(u,v,w,y)=K(F_{u},F_{v},F_{w},F_{y})$. We employ two distinct coordinate models for $V(\m)$, both grounded in the symmetries established in Lemma~\ref{l:pairings}.

\emph{The orbit model} is applied to $\SO(10)/\U(5)$ and the Grassmannians. It introduces a variable $a_{uv}=K(u,v,u,v)$ for each pair $u<v$, which implies $K(u,u,v,v)=-2a_{uv}$; a variable $b_{u;vw}=K(u,v,u,w)$ for each index $u$ and each pair $v<w$ with $u\notin\{v,w\}$, yielding $K(u,u,v,w)=-2b_{u;vw}$; and a variable $c_{\{uv|wy\}}=K(u,v,w,y)$ for each of the three pairings $\{\{u,v\},\{w,y\}\}$ of every four-element index set $\{u,v,w,y\}$. Any evaluation where an index appears three or four times vanishes identically. According to Lemma~\ref{l:pairings}\ref{i:pair-i}--\ref{i:pair-iii}, these variables parametrise the $4$-linear forms satisfying the pair symmetries in~\eqref{eq:K2c}, the exchange symmetry of Lemma~\ref{l:pairings}\ref{i:pair-i}, and the cyclic identities for multisets containing repeated indices. Consequently, $V(\m)$ is precisely the solution space of the \emph{cyclic rows} $c_{\{uv|wy\}}+c_{\{uy|vw\}}+c_{\{uw|vy\}}=0$, with one such row for each four-element set $\{u,v,w,y\}$. This yields $\binom N2+N\binom{N-1}2+3\binom N4$ variables and $\binom N4$ cyclic rows, the latter having pairwise disjoint supports.

\emph{The pair--pair model} is utilised for $\Sp(n)/\U(n)$ and $\SU(2n)/\Sp(n)$. It assigns a single variable $k_{\{uv|wy\}}$ to each unordered pair $\{\{u,v\},\{w,y\}\}$ of unordered index pairs, allowing repetitions. This formulation inherently encodes the pair symmetries in~\eqref{eq:K2c} and the exchange symmetry of Lemma~\ref{l:pairings}\ref{i:pair-i}, resulting in $\binom{M+1}2$ variables, where $M=\binom{N+1}2$. For every four-element multiset $\{i\le j\le k\le l\}$ of indices, there is exactly one cyclic row, constructed from the three pairings with their respective multiplicities:
\begin{gather*}
	k_{\{ij|kl\}}+k_{\{ik|jl\}}+k_{\{il|jk\}}=0,\qquad k_{\{uu|vw\}}+2k_{\{uv|uw\}}=0,\\
	k_{\{uu|vv\}}+2k_{\{uv|uv\}}=0,\qquad3k_{\{uu|uv\}}=0,\qquad3k_{\{uu|uu\}}=0.
\end{gather*}
By Lemma~\ref{l:pairings}\ref{i:pair-ii}, the solution space of this system is $V(\m)$. Because each variable uniquely determines its underlying multiset, the cyclic rows possess pairwise disjoint supports, and every variable appears in exactly one such row.

In both frameworks, setting any subset of variables to zero preserves the property that the restricted cyclic rows maintain pairwise disjoint supports. The worksheets handle these rows either by exact elimination (solving each row for the variable with the smallest index to form the \emph{cyclic quotient}), or by retaining them directly within the final matrix.

\subsection{Sieves}
\label{ss:m-sieves}
Prior to generating any evaluation rows, each certificate eliminates coordinates that are known to vanish identically on $\sT_{*}$.
\begin{itemize}[leftmargin=2em]
	\item \emph{The chart sieve.} Any coordinate whose arguments are entirely contained within $\m_{r}$ for some chart $M_{r}$ must vanish on $\sT_{*}$, following directly from the definitions of $\Tnew(\m)$ and $\sT'(\m)$. In the certificates below, the basis elements of $\cB(\m)$ selected for this purpose are those whose support (or, in the Grassmannian setting, whose row or column) avoids the deleted label. As established in Sections~\ref{s:single} and~\ref{s:rowcol}, these elements necessarily lie in $\m_{r}$.
	\item \emph{The commuting sieve.} According to Lemma~\ref{t:E}, any $K\in\sT(\m)$ evaluates to zero on a coordinate where one argument commutes with both arguments of the opposite pair. The worksheets verify the commutation of basis elements exactly over $\Q$.
\end{itemize}
Because every eliminated coordinate vanishes on $\sT_{*}$, the projection of $\sT_{*}$ onto the remaining coordinates is injective, and its image continues to satisfy the restricted cyclic rows.

\subsection{Rows}
\label{ss:m-rows}
Let $X=\sum_{u}x_{u}F_{u}$ and $P=\sum_{u}p_{u}F_{u}$, and define $U=R(X,P)P$ and $V=R(P,X)X$, with respective coordinates $U_{y}$ and $V_{y}$. Expanding by multilinearity yields
\begin{align*}
	L^{21}_{X,P}(K)&=\sum_{u,v,w,y}K(u,v,w,y)\bigl(x_{u}x_{v}p_{w}U_{y}-p_{u}p_{v}x_{w}V_{y}\bigr),\\
	L^{22}_{X,P}(K)&=\sum_{u,v,w,y}K(u,v,w,y)\bigl(x_{u}x_{v}U_{w}U_{y}-p_{u}p_{v}V_{w}V_{y}\bigr).
\end{align*}
Here, $U$ and $V$ are determined via the curvature table $R(F_{u},F_{v})F_{w}=\sum_{y}c^{y}_{uvw}F_{y}$, which is derived from~\eqref{eq:curv}. Upon substituting a coordinate model, evaluating at a fixed pair $(X,P)$ produces a linear equation in the coordinates. This equation is satisfied by every element of $\sT_{(3)}(\m)$ when derived from~\eqref{eq:K21}, and by every element of $\sT(\m)$ when derived from~\eqref{eq:K22}. We refer to these as \emph{K21 rows} and \emph{K22 rows}, respectively. Because $L^{21}_{X,P}(K)$ is bihomogeneous of bidegree $(3,3)$ in $(X,P)$ and $L^{22}_{X,P}(K)$ is of bidegree $(4,4)$, each coefficient of these polynomials in $(x,p)$ depends on at most three (or four) coordinates of $X$ and $P$. This structural property explains why several worksheets sample $X$ and $P$ using exactly three (or four) nonzero coordinates, although this choice is purely for computational efficiency and does not affect the logical validity of the proofs.

\subsection{Exactness}
\label{ss:m-lift}
For a prime $p$, let $\Z_{(p)}\subseteq\Q$ denote the ring of rational numbers whose denominators are coprime to $p$.

\begin{lemma}[Minor lift]\label{l:lift}
	Let $A$ be a matrix with entries in $\Z_{(p)}$, and let $\bar A$ denote its reduction modulo $p$. Then $\rk_{\Q}A\ge\rk_{\Fp}\bar A$, which implies $\dim_{\Q}\Ker A\le(\#\text{columns})-\rk_{\Fp}\bar A$.
\end{lemma}

\begin{proof}
	Any nonzero minor of $\bar A$ is the reduction of the corresponding minor of $A$; consequently, the latter must also be nonzero.
\end{proof}

All finite-field computations utilise the prime $p=32749$. Since $p\equiv1\pmod4$, there exists an element $\iota\in\Fp$ satisfying $\iota^{2}=-1$. The worksheets for the families~\hyperref[fam:I]{(I)}--\hyperref[fam:III]{(III)} compute all Lie brackets and curvature coefficients over $\Q$, relative to bases whose Gram matrices are verified to be diagonal, and perform the reduction modulo $p$ only at the final stage; the denominators encountered are explicitly printed and are confirmed to be coprime to $p$. Conversely, the worksheets for $G^{\bc}_{3,3}$ and $G^{\bh}_{k,\ell}$ compute directly over $\Fp$, mapping $\ir\mapsto\iota$. This approach is entirely rigorous: relative to the chosen real bases, the Gram entries, structure constants, and curvature coefficients are rational numbers. These are derived from the entries of the basis matrices, which reside in $\Z[\ir]$, via ring operations, multiplication by $\frac12$, and division by the diagonal Gram entries. The worksheets confirm that the Gram matrices are diagonal and invertible modulo $p$, ensuring that these diagonal entries are units in $\Z_{(p)}$. The ring homomorphism $\Z_{(p)}[\ir]\to\Fp$, defined by $\ir\mapsto\iota$, then maps each of these rational quantities to the exact value computed in the worksheet. Furthermore, the sampled vectors $X$ and $P$ possess small integer coordinates. Thus, in every instance, the computed matrix is the reduction modulo $p$ of a matrix with entries in $\Z_{(p)}$ whose rows vanish on $\sT_{*}$. Rescaling a row by a unit in $\Fp$ or discarding duplicate rows leaves the rank unchanged. The Maple worksheets, meanwhile, perform all computations exactly over $\Q$.

\subsection{The rank--nullity squeeze}
\label{ss:m-squeeze}

\begin{proposition}\label{p:squeeze}
	Let $A$ be a matrix with entries in $\Z_{(p)}$, and assume that $\sT_{*}$ embeds linearly into $\Ker(A\otimes\br)$. If $(\#\text{columns})-\rk_{\Fp}\bar A=d_{*}$, then $\sT_{*}=\cD_{*}$.
\end{proposition}

\begin{proof}
	By Lemma~\ref{l:lift}, we have $\dim\sT_{*}\le\dim_{\br}\Ker(A\otimes\br)=\dim_{\Q}\Ker A\le d_{*}$. Given that $\cD_{*}\subseteq\sT_{*}$ and $\dim\cD_{*}=d_{*}$, equality must hold.
\end{proof}

Within the certificates, this embedding is realised by the projection onto the surviving coordinates defined in Subsection~\ref{ss:m-sieves}, followed, where applicable, by the cyclic quotient. The rows of $A$ consist of the cyclic, K21, and K22 rows. In every certificate, the computed nullity matches $d_{*}$ exactly. A nullity strictly below $d_{*}$ would contradict the inclusion $\cD_{*}\subseteq\sT_{*}$, while a nullity exceeding $d_{*}$ would simply indicate that additional rows are required.

\begin{proposition}[Codimension one]\label{p:codim1}
	Let $W\subseteq V(\m)$ be the solution space of a given set of K21 rows, and suppose that $\dim W=\dim\cD(\m)+1$. If $L^{22}_{X,P}(K)\ne0$ for some $K\in W$ and some $X,P\in\m$, then $\sT(\m)=\cD(\m)$.
\end{proposition}

\begin{proof}
	By Lemma~\ref{l:KQ}, we have the chain of inclusions $\cD(\m)\subseteq\sT(\m)\subseteq\sT_{(3)}(\m)\subseteq W$. The linear functional $K\mapsto L^{22}_{X,P}(K)$ vanishes identically on $\sT(\m)$ but not on the entirety of $W$. Consequently, $\sT(\m)$ is confined to a hyperplane within $W$, implying $\dim\sT(\m)\le\dim\cD(\m)$. Combined with the known inclusion, this yields $\sT(\m)=\cD(\m)$.
\end{proof}

\subsection{Splitting by characters}
\label{ss:m-characters}

Let $A\subseteq H$ be a finite abelian subgroup whose image $\Ad(A)\subseteq\mathrm{GL}(\g)$ has exponent $2$ (meaning, for instance, that an element of order $4$ in $A$ may act on $\g$ as an involution). Suppose also that the elements of $\cB(\m)$ and $\cB(\h)$ are eigenvectors for every element of $\Ad(A)$. Since only the action of $A$ on $\g$ enters the subsequent arguments, we may replace $A$ by $\Ad(A)$, which is a group of automorphisms of $\g$ preserving $\h$ and $\m$, and thereby assume that $A$ itself has exponent $2$. For $g$ in this group, we retain the notation $\Ad(g)$ for its action. We then have $\Ad(g)F_{u}=\chi_{u}(g)F_{u}$ and $\Ad(g)\eta_{a}=\psi_{a}(g)\eta_{a}$ for all $g\in A$, $F_{u}\in\cB(\m)$, and $\eta_{a}\in\cB(\h)$, where $\chi_{u},\psi_{a}\colon A\to\{\pm1\}$ are characters. Fix an isomorphism $A\cong(\Z/2)^{s}$. The characters of $(\Z/2)^{s}$ are the maps $\gamma\mapsto(-1)^{\beta\cdot\gamma}$ with $\beta\in(\Z/2)^{s}$, where $\beta\cdot\gamma=\sum_{i=1}^{s}\beta_{i}\gamma_{i}\in\Z/2$~\cite[Example~4.4.10 and Proposition~4.5.1]{Ste}. The worksheets encode these characters by the bit masks $\beta$, so that the product of two characters corresponds to the bitwise exclusive or of their masks. The group $A$ acts on $4$-linear forms on $\m$ via
\[
(g\cdot K)(X_{1},\dots,X_{4})=K(\Ad(g)^{-1}X_{1},\dots,\Ad(g)^{-1}X_{4}).
\]

\begin{proposition}\label{p:characters}
	\begin{enumerate}[label=\textup{(\roman*)},leftmargin=2em]
		\item\label{i:char-i} The coordinate $K\mapsto K(u,v,w,y)$ transforms under $A$ according to the character $\chi_{u}\chi_{v}\chi_{w}\chi_{y}$. Consequently, the space of $4$-linear forms decomposes as $\bigoplus_{\chi}V_{\chi}$, where $V_{\chi}$ comprises the forms supported exclusively on coordinates of character $\chi$. The projection onto $V_{\chi}$ is given by $P_{\chi}=|A|^{-1}\sum_{g\in A}\chi(g)\,g$.
		\item\label{i:char-ii} If every chart $\m_{r}$ employed is $\Ad(A)$-stable, then $\sT_{*}$ is $A$-stable, yielding the decomposition $\sT_{*}=\bigoplus_{\chi}\sT_{*,\chi}$ with $\sT_{*,\chi}=\sT_{*}\cap V_{\chi}$.
		\item\label{i:char-iii} Each cyclic row involves coordinates of a single character, ensuring that the columns of the cyclic quotient possess well-defined characters.
		\item\label{i:char-iv} If a linear form $L$ on the coordinate space vanishes on $\sT_{*}$, then its restriction $L_{\chi}=L\circ P_{\chi}$ to the coordinates of character $\chi$ also vanishes on $\sT_{*}$.
		\item\label{i:char-v} The map $\Phi_{M}$ is $\Ad(H)$-equivariant. Hence $\cD_{*}=\bigoplus_{\chi}\cD_{*,\chi}$, where $\cD_{*,\chi}$ is the image of the span of those products $\eta^{a}\odot\eta^{b}$ of dual basis elements in the parameter space of $\cD_{*}$ that satisfy $\psi_{a}\psi_{b}=\chi$.
	\end{enumerate}
	It follows that if $A_{\chi}$ denotes the matrix of the restricted rows $L_{\chi}$ acting on the $n_{\chi}$ columns of character $\chi$, then $\dim\sT_{*}\le\sum_{\chi}(n_{\chi}-\rk_{\Fp}\bar A_{\chi})$. If this sum equals $d_{*}$, then $\sT_{*}=\cD_{*}$.
\end{proposition}

\begin{proof}
	\ref{i:char-i} Because $\chi_{u}(g)^{-1}=\chi_{u}(g)$, we obtain $(g\cdot K)(u,v,w,y)=(\chi_{u}\chi_{v}\chi_{w}\chi_{y})(g)\,K(u,v,w,y)$, and, since the characters of $A$ take values in $\{\pm1\}$, the first orthogonality relations~\cite[Theorem~4.3.9]{Ste} give $|A|^{-1}\sum_{g\in A}\chi(g)\chi'(g)=\delta_{\chi\chi'}$; hence $(P_{\chi}K)(u,v,w,y)$ equals $K(u,v,w,y)$ if $\chi_{u}\chi_{v}\chi_{w}\chi_{y}=\chi$, and $0$ otherwise. \ref{i:char-ii} For any $h\in H$, $\Ad(h)$ is an automorphism of $\g$ that preserves both $\h$ and $\m$; it therefore preserves the curvature tensor, satisfying $L^{2j}_{X,P}(h\cdot K)=L^{2j}_{\Ad(h)^{-1}X,\Ad(h)^{-1}P}(K)$ for $j=1,2$, which establishes that $\sT(\m)$ is $\Ad(H)$-stable. If the charts $\m_{r}$ are $\Ad(A)$-stable, $\sT_{*}$ inherits this stability. Since $P_{\chi}$ is a linear combination of elements of $A$ and $\sum_{\chi}P_{\chi}=1$, the decomposition follows. \ref{i:char-iii} The terms of a cyclic row are evaluations on reorderings of the same four basis vectors. \ref{i:char-iv} For $K\in\sT_{*}$, we have $P_{\chi}K\in\sT_{*}$ by~\ref{i:char-ii}, so $L_{\chi}(K)=L(P_{\chi}K)=0$. \ref{i:char-v} By~\eqref{eq:KQ}, $K_{g\cdot Q}=g\cdot K_{Q}$, and $\Phi_{M}$ is injective by Lemma~\ref{l:nosyz}. For the final assertion, $\sT_{*,\chi}$ embeds into the kernel of $A_{\chi}\otimes\br$ via~\ref{i:char-ii}--\ref{i:char-iv}, allowing Lemma~\ref{l:lift} to be applied blockwise; the conclusion then follows exactly as in Proposition~\ref{p:squeeze}.
\end{proof}

Only the sum of the block nullities is logically consequential. The worksheets additionally compute the block targets $\dim\cD_{*,\chi}$ by counting pairs of elements in $\cB(\h)$ according to~\ref{i:char-v}; these targets function as both a stopping criterion and a consistency check. The tangent characters $\chi_{u}$, however, are strictly essential and are explicitly listed below for each family where this splitting is applied.

\subsection{The characters used}
\label{ss:m-charlist}
\begin{itemize}[leftmargin=2em]
	\item \emph{$\SO(2n)/\U(n)$.} Let $\varepsilon=\diag(\varepsilon_{0},\dots,\varepsilon_{n-1})$ with $\varepsilon_{i}=\pm1$. The element $\diag(\varepsilon,\varepsilon)\in\U(n)$ acts on $C_{ij}$ and $C'_{ij}$ by multiplication with $\varepsilon_{i}\varepsilon_{j}$. Since $-I_{2n}$ acts trivially, the effective group is $A\cong(\Z/2)^{n-1}$, obtained by fixing $\varepsilon_{n-1}=1$.
	\item \emph{$\Sp(n)/\U(n)$.} The element $\diag(u,\bar u)$ for $u\in\U(n)$ acts on $\m$ via $Y\mapsto uYu^{T}$. Real sign changes $u=\varepsilon$ multiply the off-diagonal entries $Y_{ij}$ and $Y_{ji}$ by $\varepsilon_{i}\varepsilon_{j}$ while leaving the diagonal entries fixed. The element $u=\ir I_{n}$ acts as $-1$ on $\m$, and thus trivially on $4$-linear forms. This yields $A\cong(\Z/2)^{n-1}$.
	\item \emph{$\SU(2n)/\Sp(n)$.} The element $\diag(u,\bar u)\in\Sp(n)$ for $u\in\U(n)$ acts via $a\mapsto uau^{-1}$ and $b\mapsto ubu^{T}$. Sign changes multiply the off-diagonal elements of $\cB(\m)$ by $\varepsilon_{i}\varepsilon_{j}$ and fix the Cartan part. The element $u=\ir I_{n}$ fixes the $a$-sector and acts as $-1$ on the $b$-sector. Consequently, $A\cong(\Z/2)^{n}$, incorporating one additional \emph{sector bit}.
\end{itemize}
On $\h$, these same groups act on the standard bases via the analogous sign changes.

\subsection{The role of sampling}
\label{ss:m-sampling}

The vectors $X$ and $P$ are generated pseudo-randomly, a procedure that serves solely to determine which evaluation rows are computed. No probabilistic arguments, such as the Schwartz--Zippel lemma~\cite{Sch,Zip,DL}, enter any of the proofs; every computational certificate constitutes an exact verification. Indeed, for any specific choice of $(X,P)$, the resulting K21 or K22 row represents a linear equation satisfied by all elements of $\sT_{*}$ (Subsection~\ref{ss:m-rows}). In the finite-field computations, this row is precisely the reduction modulo $p$ of an equation with entries in $\Z_{(p)}$ (Subsection~\ref{ss:m-lift}). Consequently, Lemma~\ref{l:lift} and Propositions~\ref{p:squeeze}, \ref{p:codim1}, and~\ref{p:characters} remain fully applicable to the rows actually generated, irrespective of the sampling method. The random selection influences only the efficiency with which a certificate reaches its conclusion. Because $\cD_{*}\subseteq\sT_{*}$, Lemma~\ref{l:lift} guarantees that the computed nullity can never fall below $d_{*}$; an unfortunate choice of samples may simply yield a nullity strictly greater than $d_{*}$, necessitating the generation of additional rows. Thus, while sampling dictates the computational cost of a certificate, it has no bearing on its logical validity.

\section{Base cases for the families with one deleted index}
\label{s:cert-single}

\subsection{\texorpdfstring{$\SO(10)/\U(5)$}{SO(10)/U(5)}}
\label{ss:c-SO10}
\emph{Reduction.} The reduction utilizes all five charts $\SO(8)/\U(4)$, which are decomposable (as established at the end of Subsection~\ref{ss:single-induction}), intersecting at $\SO(6)/\U(3)\cong\bc P^{3}$. Because the elements of the standard basis of $\ug(5)$ involve at most two labels, every pair is contained in some $\h_{r}$ (the worksheet confirms $0$ uncovered pairs); consequently, $d_{*}=\dim\cD'(\m)=0$.

\emph{Coordinates.} We use the orbit model with the inner product $-\tfrac12\Tr$, yielding a Gram matrix of $2I_{20}$ and $3160$ nonzero integer curvature coefficients. A coordinate passes the sieve for all five charts if and only if the supports of its arguments collectively cover all five labels. Since two elements of $\cB(\m)$ cover at most four labels, no $a$-variable survives. Applying inclusion-exclusion over the $s(s-1)$ elements of $\cB(\m)$ supported within a fixed set of $s$ labels, we determine the number of three- and four-element subsets of $\cB(\m)$ that cover all labels:
\[
T_{5}=\tbinom{20}3-5\tbinom{12}3+10\tbinom63=240,\qquad F_{5}=\tbinom{20}4-5\tbinom{12}4+10\tbinom64=2520.
\]
This yields $3T_{5}=720$ surviving $b$-variables, $3F_{5}=7560$ surviving $c$-variables, and $2520$ cyclic rows of rank $2520$; the cyclic quotient therefore has dimension $8280-2520=5760$.

\emph{Characters.} The group is $A\cong(\Z/2)^{4}$. The character of a coordinate is dictated by the set of labels appearing an odd number of times across the supports of its four arguments. For a surviving coordinate, these multiplicities constitute a partition of $8$ into five positive parts--specifically $4{+}1{+}1{+}1{+}1$, $3{+}2{+}1{+}1{+}1$, or $2{+}2{+}2{+}1{+}1$--yielding four, four, or two odd parts, respectively. Thus, the trivial character is absent; the ten characters with two odd labels produce blocks of $272$ columns, and the five characters with four odd labels yield blocks of $608$ columns, satisfying $10\cdot272+5\cdot608=5760$.

\emph{Rows and result.} Generating $2500$ K21 samples produces between $1038$ and $1527$ rows per block, with every block achieving full column rank; no additional rows are required. Hence $\sT'(\m)=0$.

\subsection{\texorpdfstring{$\Sp(3)/\U(3)$}{Sp(3)/U(3)}}
\label{ss:c-Sp3}
\emph{No reduction.} Here $\dim\m=12$, $\dim\h=9$, and $d_{*}=\dim\cD(\m)=45$.

\emph{Computation.} The inner product is $-\tfrac14\Tr$ on the realified matrices, resulting in a diagonal Gram matrix with entries $1$ and $2$, and $960$ nonzero integer curvature coefficients. The pair--pair model yields $3081$ variables; the commuting sieve eliminates $1530$, leaving $1551$ surviving variables. There are $705$ cyclic rows ($564$ of size $2$ and $141$ of size $3$), producing a quotient of dimension $846$. The group $A\cong(\Z/2)^{2}$ partitions the quotient into blocks of $246$, $200$, $200$, and $200$ columns. The characters of $\cB(\h)$ are trivial on the three diagonal elements and equal $\varepsilon_i\varepsilon_j$ on the two elements with support $\{i,j\}$, establishing block targets of $15$, $10$, $10$, and $10$. Drawing $400$ K21 samples yields $372$, $330$, $329$, and $339$ rows, with ranks $231$, $190$, $190$, and $190$; the total nullity is $45$. Hence $\sT(\m)=\cD(\m)$.

\subsection{\texorpdfstring{$\Sp(4)/\U(4)$}{Sp(4)/U(4)}}
\label{ss:c-Sp4}
\emph{Reduction.} We use a single chart obtained by deleting the label $3$, yielding $\Sp(3)/\U(3)$ (Subsection~\ref{ss:c-Sp3}). Here $d_{0}=9$, $d_{1}=7$, and $d_{*}=\dim\Dnew(\m)=63+28=91$.

\emph{Computation.} There are $3304$ nonzero integer curvature coefficients. The pair--pair model provides $22155$ variables; the chart sieve removes $\binom{79}2=3081$, and the commuting sieve removes $10867$, leaving $8207$ surviving variables. The $3710$ cyclic rows ($2923$ of size $2$ and $787$ of size $3$) yield a quotient of $4497$. The group $A\cong(\Z/2)^{3}$ forms blocks of $601,\allowbreak 632,\allowbreak 632,\allowbreak 432,\allowbreak 632,\allowbreak 432,\allowbreak 432,\allowbreak 704$ columns with targets $13,\allowbreak 16,\allowbreak 16,\allowbreak 6,\allowbreak 16,\allowbreak 6,\allowbreak 6,\allowbreak 12$. Using $1400$ K21 samples produces ranks $588,\allowbreak 616,\allowbreak 616,\allowbreak 426,\allowbreak 616,\allowbreak 426,\allowbreak 426,\allowbreak 692$; the total rank is $4406$ and the total nullity is $91$. Hence $\Tnew(\m)=\Dnew(\m)$.

\subsection{\texorpdfstring{$\Sp(5)/\U(5)$}{Sp(5)/U(5)}}
\label{ss:c-Sp5}
\emph{Reduction.} The reduction employs all five charts $\Sp(4)/\U(4)$ (Subsection~\ref{ss:c-Sp4}), intersecting at $\Sp(3)/\U(3)$. The worksheet confirms that every pair of elements in $\cB(\h)$ is contained in some $\h_{r}$, so $d_{*}=0$.

\emph{Computation.} There are $8460$ nonzero integer curvature coefficients. The pair--pair model yields $108345$ variables; the chart sieve removes $82245$, and the commuting sieve removes $19860$, leaving $6240$ surviving variables. The $3080$ cyclic rows ($3000$ of size $2$ and $80$ of size $3$) produce a quotient of $3160$. The group $A\cong(\Z/2)^{4}$ creates blocks of $108$ columns (ten characters) and $416$ columns (five characters), with the trivial character absent. Generating $7000$ K21 samples achieves full column rank in every block. Hence $\sT'(\m)=0$.

\subsection{\texorpdfstring{$\SU(8)/\Sp(4)$}{SU(8)/Sp(4)}}
\label{ss:c-SU8}
\emph{Reduction.} Using the nested Cartan basis, we take a single chart obtained by deleting the label $3$; the elements of $\cB(\m)$ avoiding this label span its tangent space (Remark~\ref{r:AII-span}). The chart is $\SU(6)/\Sp(3)$, which is decomposable by~\cite[\S4.6]{EL}. Here $d_{0}=21$, $d_{1}=15$, and $d_{*}=\dim\Dnew(\m)=315+120=435$.

\emph{Computation.} The inner product is $-\tfrac14\Tr$ on the realified matrices, yielding a diagonal Gram matrix and $11264$ nonzero curvature coefficients with denominators in $\{1,3\}$. The pair--pair model provides $71631$ variables; the chart sieve removes $\binom{106}2=5565$, and the commuting sieve removes $13683$, leaving $52383$ surviving variables. The $20679$ cyclic rows ($9654$ of size $2$ and $11025$ of size $3$) yield a quotient of $31704$. The group $A\cong(\Z/2)^{4}$ produces sixteen blocks, with the following column counts and targets categorized by the sector bit:
\begin{align*}
	\text{columns, sector bit }0\colon&\quad2192,\ 2058,\ 2058,\ 1764,\ 2180,\ 1668,\ 1668,\ 2320,\\
	\text{columns, sector bit }1\colon&\quad2080,\ 2058,\ 2058,\ 1764,\ 2180,\ 1668,\ 1668,\ 2320,\\
	\text{targets, sector bit }0\colon&\quad37,\ 40,\ 40,\ 14,\ 40,\ 14,\ 14,\ 24,\\
	\text{targets, sector bit }1\colon&\quad26,\ 40,\ 40,\ 14,\ 40,\ 14,\ 14,\ 24.
\end{align*}
Drawing $5000$ K21 samples brings every block to its target nullity; the total rank is $31269$ and the total nullity is $435$. Hence $\Tnew(\m)=\Dnew(\m)$.

\subsection{\texorpdfstring{$\SU(10)/\Sp(5)$}{SU(10)/Sp(5)}}
\label{ss:c-SU10}
\emph{Reduction.} With the nested Cartan basis, we use a single chart obtained by deleting the label $4$, yielding $\SU(8)/\Sp(4)$ (Subsection~\ref{ss:c-SU8}). Here $d_{0}=36$, $d_{1}=19$, and $d_{*}=\dim\Dnew(\m)=684+190=874$.

\emph{Computation.} There are $37360$ nonzero curvature coefficients with denominators in $\{1,2,3,6\}$. The pair--pair model yields $490545$ variables; the chart sieve removes $71631$, and the commuting sieve removes $147942$, leaving $270972$ surviving variables. The $115054$ cyclic rows ($74190$ of size $2$ and $40864$ of size $3$) produce a quotient of $155918$. The group $A\cong(\Z/2)^{5}$ forms thirty-two blocks, the largest containing $6608$ columns. After $20000$ K21 samples, the nullity of every block exceeds its target; an additional $5000$ K21 samples bring two of the blocks to their targets, and $6000$ K22 samples bring the remaining thirty blocks to their targets. The total rank is $155044$ and the total nullity is $874$. Hence $\Tnew(\m)=\Dnew(\m)$.

\section{Base cases for the families with deleted rows and columns}
\label{s:cert-rowcol}

The certificates for $G^{\bc}_{2,2}$, $G^{\bc}_{2,3}$, and $G^{\bc}_{2,4}$ are implemented as Maple worksheets that perform exact computations over $\Q$. These worksheets employ the orbit model, an orthonormal basis of $\m$ for $-\tfrac12\Re\Tr$ (consisting of elements whose upper-right block contains a single nonzero entry of either $1$ or $\ir$), and Proposition~\ref{p:codim1}. The remaining certificates are implemented as SageMath worksheets over $\Fp$, with $p=32749$ and $\ir\mapsto\iota$. These employ the orbit model together with the chart sieve whenever a reduction is applied, but use neither the commuting sieve nor the splitting by characters.

\subsection{\texorpdfstring{$G^{\bc}_{2,2}$}{GC(2,2)}}
\label{ss:c-GC22}
\emph{No reduction.} For this space, $\dim\m=8$, $\dim\h=7$, and $\dim\cD(\m)=28$.

\emph{Computation.} The orbit model yields $28+168+210=406$ variables. Identity~\eqref{eq:K21} is expanded symbolically in the $16$ coordinates of $(X,P)$, and all resulting coefficients are imposed alongside the $70$ cyclic rows. The solution space $W=\sT_{(3)}(\m)$ of this system has dimension $29$. The general form $K_{Q}$ for $Q\in\Sym^{2}\h^{*}$ is constructed using a basis of $\h$ (specifically, the elements $\ir\sigma_{1}$, $\ir\sigma_{2}$, $\ir\sigma_{3}$ in each diagonal block, together with $\ir\diag(1,1,-1,-1)$). Solving for the elements of $W$ that are orthogonal to all $K_{Q}$ under the positive-definite Euclidean pairing $\sum K(i,j,k,l)K'(i,j,k,l)$ of their coefficient arrays leaves a single free parameter, $y_{29}$. This confirms that $\dim\cD(\m)=28$, in agreement with Lemma~\ref{l:nosyz}, and establishes the decomposition $W=\cD(\m)\oplus\br K_{1}$, where $K_{1}$ corresponds to $y_{29}=1$. The coefficients of the polynomial $L^{22}_{X,P}(y_{29}K_{1})$ in $(X,P)$ are $\pm14y_{29}$, $\pm28y_{29}$, $\pm42y_{29}$, $\pm56y_{29}$, $\pm70y_{29}$, $\pm84y_{29}$, and $\pm112y_{29}$. Applying Proposition~\ref{p:codim1}, we conclude that $\sT(\m)=\cD(\m)$.

\subsection{\texorpdfstring{$G^{\bc}_{2,3}$}{GC(2,3)}}
\label{ss:c-GC23}
\emph{No reduction.} In this case, $\dim\m=\dim\h=12$ and $\dim\cD(\m)=78$.

\emph{Computation.} Proceeding as for $G^{\bc}_{2,2}$, we obtain $66+660+1485=2211$ orbit variables and $495$ cyclic rows. Imposing all coefficients of~\eqref{eq:K21} yields $\dim\sT_{(3)}(\m)=79$. The general $K_{Q}$ is constructed from a basis of $\h$ comprising three elements of $\su(2)$, eight elements of $\su(3)$, and $\ir\diag(3,3,-2,-2,-2)$. The elements of $\sT_{(3)}(\m)$ orthogonal to all $K_{Q}$ constitute a one-dimensional space parameterized by $y_{77}$. The coefficients of $L^{22}_{X,P}$ restricted to this space are $\pm44y_{77}$, $\pm88y_{77}$, $\pm132y_{77}$, and $\pm\tfrac{22}5y_{77},\dots,\pm\tfrac{704}5y_{77}$. Since \code{solve} returns $y_{77}=0$, Proposition~\ref{p:codim1} implies $\sT(\m)=\cD(\m)$.

\subsection{\texorpdfstring{$G^{\bc}_{2,4}$}{GC(2,4)}}
\label{ss:c-GC24}
\emph{No reduction.} Here, $\dim\m=16$, $\dim\h=19$, and $\dim\cD(\m)=190$.

\emph{Computation.} The orbit model provides $120+1680+5460=7260$ variables, alongside $\binom{16}{4}=1820$ cyclic rows. Instead of expanding~\eqref{eq:K21} symbolically across the $32$ coordinates of $(X,P)$, the worksheet evaluates the identity at $15000$ pseudo-random integer pairs $(X,P)$. Every nonzero evaluation produces an exact K21 row with integer coefficients. The solution space $W$ of these rows combined with the cyclic rows has dimension $191$. The general $K_{Q}$ is constructed from a basis of $\h$ consisting of three elements of $\su(2)$, fifteen elements of $\su(4)$, and $\ir\diag(2,2,-1,-1,-1,-1)$. The elements of $W$ orthogonal to all $K_{Q}$ under the Euclidean pairing of coefficient arrays form a one-dimensional space parameterized by $y_{191}$. This confirms $\dim\cD(\m)=190$, aligning with Lemma~\ref{l:nosyz}, and yields the decomposition $W=\cD(\m)\oplus\br K_{1}$, where $K_{1}$ corresponds to $y_{191}=1$. Finally, the worksheet evaluates~\eqref{eq:K22} at pseudo-random integer pairs $(X,P)$ until a nonzero value occurs, and obtains, for such a pair, $L^{22}_{X,P}(y_{191}K_{1})=15960\,y_{191}$. By Proposition~\ref{p:codim1}, we conclude $\sT(\m)=\cD(\m)$.

\subsection{\texorpdfstring{$G^{\bc}_{3,3}$}{GC(3,3)}}
\label{ss:c-GC33}
\emph{Reduction.} The reduction employs a single chart obtained by deleting the last row of $B\in\Mat_{3\times3}(\bc)$, which yields $G^{\bc}_{2,3}$ (Subsection~\ref{ss:c-GC23}). Here, $d_{0}=12$, $d_{1}=5$, and $d_{*}=\dim\Dnew(\m)=60+15=75$.

\emph{Computation.} The Gram matrix has rank $18$ and vanishing off-diagonal entries, and there are $1908$ nonzero curvature coefficients. The number of variables possessing at least one argument outside the chart is
\[
\Bigl[\tbinom{18}2+18\tbinom{17}2+3\tbinom{18}4\Bigr]-\Bigl[\tbinom{12}2+12\tbinom{11}2+3\tbinom{12}4\Bigr]=9570,
\]
accompanied by $\binom{18}4-\binom{12}4=2565$ cyclic rows. K21 rows are appended to the cyclic rows until the total count exceeds $14005$. The resulting system comprises $14189$ rows, with a rank of $9495$ and a nullity of $75$. Consequently, $\Tnew(\m)=\Dnew(\m)$.

\subsection{The quaternionic model}
\label{ss:c-GHmodel}
The worksheets for $G^{\bh}_{k,\ell}$ represent quaternions using complex $2\times2$ blocks over $\Fp$:
\[
1\mapsto I_{2},\qquad\ir\mapsto\diag(\iota,-\iota),\qquad\jr\mapsto\begin{pmatrix}0&1\\-1&0\end{pmatrix},\qquad\kr\mapsto\begin{pmatrix}0&\iota\\ \iota&0\end{pmatrix},
\]
and verify the quaternion relations; this corresponds to the reduction modulo $p$ of the standard embedding of $\bh$ into $\Mat_{2}(\bc)$. The tangent space is $\m=\{X_{B}\}$, where $X_{B}=\left(\begin{smallmatrix}0&-B^{*}\\B&0\end{smallmatrix}\right)$ and $B\in\Mat_{\ell\times k}(\bh)$, equipped with the basis $\cB(\m)$ from Subsection~\ref{ss:GH}, and $\cB(\h)$ is the union of the standard bases of $\spg(k)$ and $\spg(\ell)$ given therein.

\subsection{\texorpdfstring{$G^{\bh}_{2,2}$}{GH(2,2)}}
\label{ss:c-GH22}
\emph{No reduction.} Here $\dim\m=16$, $\dim\h=20$, and $d_{*}=\dim\cD(\m)=210$.

\emph{Computation.} There are $7260$ orbit variables; the $1820$ cyclic rows have rank $1820$, leaving $5440=\frac1{12}\cdot16^{2}\cdot(16^{2}-1)=\dim V(\m)$. The worksheet constructs the $210$ vectors $K_{Q}$ for the products of pairs of dual basis elements of $\cB(\h)$, verifying that they have rank $210$ and that every generated row vanishes on them. Deterministic K21 and K22 rows at $(X,P)=(F_{i},F_{j})$, $(F_{i}+F_{j},F_{k})$, and $(F_{i},F_{j}+F_{k})$ for $i<j<k$ ($1152$ distinct nonzero rows), followed by two rounds of $2000$ pseudo-random pairs $(X,P)$, each yielding a K21 and a K22 row ($3929$ and $3954$ new distinct rows), produce ranks $2603$, $6402$, and $7050$ on the $7260$ variables, including the cyclic rows. The final system has $10855$ rows and a nullity of $210$. Hence $\sT(\m)=\cD(\m)$.

\subsection{\texorpdfstring{$G^{\bh}_{2,3}$}{GH(2,3)}}
\label{ss:c-GH23}
\emph{Reduction.} The reduction uses the three row charts $G^{\bh}_{2,2}$ (Subsection~\ref{ss:c-GH22}), intersecting at $G^{\bh}_{2,1}\cong\bh P^{2}$, where only Lemma~\ref{l:nosyz} is applied; the column charts $G^{\bh}_{1,3}\cong\bh P^{3}$ are omitted. A pair of elements in $\cB(\h)$ is not contained in any $\h_{r}$ if and only if its row labels cover all three rows: it consists either of two off-diagonal elements of $\spg(3)$ supported on different pairs of rows ($3\cdot4\cdot4=48$ pairs), or of an off-diagonal element of $\spg(3)$ and a diagonal element at the third row ($3\cdot4\cdot3=36$ pairs). Since $\cB(\h)$ is a basis, Proposition~\ref{p:reduction}\ref{i:red-ii} yields $d_{*}=\dim\cD'(\m)=84$.

\emph{Computation.} The surviving variables are $3\cdot8^{3}=1536$ $b$-variables and $3\cdot\bigl(3\binom82\cdot8^{2}\bigr)=16128$ $c$-variables, totaling $17664$, with $5376$ cyclic rows. K21 rows are added to the cyclic rows until the total reaches at least $20000$. The final system comprises $21201$ rows and $1664527$ nonzero entries, with rank $17580$ and nullity $84$. Hence $\sT'(\m)=\cD'(\m)$.

\subsection{\texorpdfstring{$G^{\bh}_{2,4}$}{GH(2,4)}}
\label{ss:c-GH24}
\emph{Reduction.} We use the four row charts $G^{\bh}_{2,3}$ (Subsection~\ref{ss:c-GH23}), intersecting at $G^{\bh}_{2,2}$. A pair of elements in $\cB(\h)$ is not contained in any $\h_{r}$ if and only if its row labels cover all four rows, which necessitates two off-diagonal elements of $\spg(4)$ supported on complementary pairs of rows; hence $d_{*}=3\cdot4\cdot4=48$ (computed in the worksheet from the row supports).

\emph{Computation.} Only $c$-variables survive: $3\cdot8^{4}=12288$, with $4096$ cyclic rows. K21 rows are added until there are at least $14500$ rows. The final system has $14656$ rows and $829524$ nonzero entries, with rank $12240$ and nullity $48$. Hence $\sT'(\m)=\cD'(\m)$.

\subsection{\texorpdfstring{$G^{\bh}_{3,3}$}{GH(3,3)}}
\label{ss:c-GH33}
\emph{Reduction.} The reduction employs the three row charts $G^{\bh}_{3,2}\cong G^{\bh}_{2,3}$ and the three column charts $G^{\bh}_{2,3}$ (Subsection~\ref{ss:c-GH23}). The intersections are $G^{\bh}_{2,2}$ (one row and one column deleted) and $G^{\bh}_{3,1}\cong G^{\bh}_{1,3}\cong\bh P^{3}$ (two rows or two columns deleted), where only Lemma~\ref{l:nosyz} is applied. Every element of $\cB(\h)$ involves only rows or only columns, so every pair of elements in $\cB(\h)$ avoids some row or some column, yielding $d_{*}=0$.

\emph{Computation.} The surviving variables are those whose arguments occupy all rows and all columns: $3\cdot3!\cdot4^{3}=1152$ $b$-variables and $39744$ $c$-variables, totaling $40896$, with $13248$ cyclic rows. K21 rows are added until there are at least $48000$ rows. The final system has $48343$ rows and $2153221$ nonzero entries, and its rank is $40896$, matching the number of columns. Hence $\sT'(\m)=0$.

\section{Proofs of the main theorems}
\label{s:proofs}

Table~\ref{tab:structure} outlines the structure of the proofs. In each instance, the computed base cases are certified in the listed order, with each relying exclusively on the preceding cases and those resolved by the cited results.

\begin{table}[ht]
	\centering\footnotesize
	\setlength{\tabcolsep}{4pt}
	\begin{tabular}{@{}llllll@{}}
		\toprule
		Theorem & Family & Induction & Computed base cases & Reductions & Certificates\\
		\midrule
		\ref{t:A} & \hyperref[fam:I]{(I)} & $n\ge6$ & $n=5$ & all charts & \ref{ss:c-SO10}\\
		\ref{t:A} & \hyperref[fam:II]{(II)} & $n\ge6$ & $n=4,5$ & one chart & \ref{ss:c-SU8}--\ref{ss:c-SU10}\\
		\ref{t:A} & \hyperref[fam:III]{(III)} & $n\ge6$ & $n=3,4,5$ & none; one chart; all charts & \ref{ss:c-Sp3}--\ref{ss:c-Sp5}\\
		\ref{t:B} & \hyperref[fam:IV]{(IV)} & $\ell\ge5$; $(3,4)$, $(4,4)$ & $(2,2)$, $(2,3)$, $(2,4)$, $(3,3)$ & none; one chart & \ref{ss:c-GC22}--\ref{ss:c-GC33}\\
		\ref{t:B} & \hyperref[fam:V]{(V)} & $\ell\ge5$; $(3,4)$, $(4,4)$ & $(2,2)$, $(2,3)$, $(2,4)$, $(3,3)$ & none; row charts; all charts & \ref{ss:c-GH22}--\ref{ss:c-GH33}\\
		\bottomrule
	\end{tabular}
	\vspace{1ex}
	\caption{Structure of the proofs of Theorems~\ref{t:A} and~\ref{t:B}.}
	\label{tab:structure}
\end{table}

\begin{proof}[Proof of Theorem~\ref{t:A}]
	By Proposition~\ref{p:topslot}, it suffices to establish $\sT(\m)=\cD(\m)$ for every $M_{n}$. For $n\le5$, this is resolved at the end of Subsection~\ref{ss:single-induction} through the cited results and the six certificates in Section~\ref{s:cert-single}: Subsection~\ref{ss:c-SO10} for family~\hyperref[fam:I]{(I)}, which relies on the decomposability of $\SO(8)/\U(4)$; Subsections~\ref{ss:c-SU8} and~\ref{ss:c-SU10} for family~\hyperref[fam:II]{(II)}, building upon the decomposability of $\SU(6)/\Sp(3)$ established in~\cite[\S4.6]{EL}; and Subsections~\ref{ss:c-Sp3}--\ref{ss:c-Sp5} for family~\hyperref[fam:III]{(III)}. For $n\ge6$, Theorem~\ref{t:single-step} and induction on $n$ yield $\sT(\m)=\cD(\m)$.
\end{proof}

\begin{proof}[Proof of Theorem~\ref{t:B}]
	By Proposition~\ref{p:topslot}, it suffices to prove $\sT(\m)=\cD(\m)$.
	
	\ref{i:B-i} Since $G^{\bc}_{k,\ell}\cong G^{\bc}_{\ell,k}$, we may assume $k\le\ell$. For $k=1$, the space $G^{\bc}_{1,\ell}=\bc P^{\ell}$ is covered by~\cite{East,ST2} and~\cite[Theorem~2]{DN}; for $\ell=1$, it reduces to $S^{2}$~\cite{Tho,Tak}. For $k\ge2$, we apply Theorem~\ref{t:two-reduction} using the base cases $G^{\bc}_{2,2}$, $G^{\bc}_{2,3}$, $G^{\bc}_{2,4}$, and $G^{\bc}_{3,3}$ from Subsections~\ref{ss:c-GC22}--\ref{ss:c-GC33}.
	
	\ref{i:B-ii} Theorem~\ref{t:two-reduction} applies, utilizing the base cases $G^{\bh}_{2,2}$, $G^{\bh}_{2,3}$, $G^{\bh}_{2,4}$, and $G^{\bh}_{3,3}$ from Subsections~\ref{ss:c-GH22}--\ref{ss:c-GH33}.
\end{proof}


\begin{thebibliography}{BMMT}
	
	\bibitem[BMMT]{BMMT}
	A.~Bolsinov, V.~Matveev, E.~Miranda, S.~Tabachnikov, \emph{Open problems, questions and challenges in finite-dimensional integrable systems}, Philos. Trans. Roy. Soc. A \textbf{376} (2018), 20170430.
	
	\bibitem[Car]{Car}
	B.~Carter, \emph{Global structure of the Kerr family of gravitational fields}, Phys. Rev. \textbf{174} (1968), 1559--1571.
	
	\bibitem[DN]{DN}
	O.~Dearricott, Y.~Nikolayevsky, \emph{Killing tensors on projective spaces}, \arxiv{2607.05819}, 2026.
	
	\bibitem[DL]{DL}
	R.~A.~DeMillo, R.~J.~Lipton, \emph{A probabilistic remark on algebraic program testing}, Inform. Process. Lett. \textbf{7} (1978), 193--195.
	
	\bibitem[East]{East}
	M.~Eastwood, \emph{Killing tensors on complex projective space}, \arxiv{2309.00589}, 2023.
	
	\bibitem[EL]{EL}
	M.~Eastwood, T.~Leistner, \emph{Prolongation and Killing two-tensors}, \arxiv{2604.17855}, 2026.
	
	\bibitem[Hel]{Hel}
	S.~Helgason, \emph{Differential geometry, Lie groups, and symmetric spaces}, Pure and Applied Mathematics~80, Academic Press, New York--London, 1978.
	
	\bibitem[Loo]{Loo}
	O.~Loos, \emph{Symmetric spaces. II: Compact spaces and classification}, W.~A.~Benjamin, New York--Amsterdam, 1969.
	
	\bibitem[MN1]{MN1}
	V.~Matveev, Y.~Nikolayevsky, \emph{Quadratic Killing tensors on symmetric spaces which are not generated by Killing vector fields}, C. R. Math. Acad. Sci. Paris \textbf{362} (2024), 1043--1049.
	
	\bibitem[MN2]{MN2}
	V.~Matveev, Y.~Nikolayevsky, \emph{On Killing tensors on Riemannian symmetric spaces}, \arxiv{2604.27950}, 2026.
	
	\bibitem[MNN]{MNN}
	V.~Matveev, A.~K.~Nguyen, Y.~Nikolayevsky, \emph{Quadratic Killing tensors on classical Lie groups are decomposable}, \arxiv{2607.04208}, 2026.
	
	\bibitem[NN]{NN}
	A.~K.~Nguyen, Y.~Nikolayevsky, \emph{Quadratic Killing tensors on some symmetric spaces of higher rank}, J. Geom. Phys. \textbf{231} (2027), 106011, \href{https://doi.org/10.1016/j.geomphys.2026.106011}{doi:10.1016/j.geomphys.2026.106011}.
	
	\bibitem[Sch]{Sch}
	J.~T.~Schwartz, \emph{Fast probabilistic algorithms for verification of polynomial identities}, J. ACM \textbf{27} (1980), 701--717.
	
	\bibitem[Ste]{Ste}
	B.~Steinberg, \emph{Representation theory of finite groups: an introductory approach}, Universitext, Springer, New York, 2012.
	
	\bibitem[ST1]{ST1}
	T.~Sumitomo, K.~Tandai, \emph{Killing tensor fields on the standard sphere and spectra of $\SO(n+1)/(\SO(n-1)\times\SO(2))$ and $\mathrm{O}(n+1)/(\mathrm{O}(n-1)\times\mathrm{O}(2))$}, Osaka J. Math. \textbf{20} (1983), 51--78.
	
	\bibitem[ST2]{ST2}
	T.~Sumitomo, K.~Tandai, \emph{On the centralizer of the Laplacian of $P_{n}(\bc)$ and the spectrum of complex Grassmann manifold $G_{2,n-1}(\bc)$}, Osaka J. Math. \textbf{22} (1985), 123--155.
	
	\bibitem[Tak]{Tak}
	M.~Takeuchi, \emph{Killing tensor fields on spaces of constant curvature}, Tsukuba J. Math. \textbf{7} (1983), 233--255.
	
	\bibitem[Tho]{Tho}
	G.~Thompson, \emph{Killing tensors in spaces of constant curvature}, J. Math. Phys. \textbf{27} (1986), 2693--2699.
	
	\bibitem[WP]{WP}
	M.~Walker, R.~Penrose, \emph{On quadratic first integrals of the geodesic equations for type $\{22\}$ spacetimes}, Comm. Math. Phys. \textbf{18} (1970), 265--274.
	
	\bibitem[Zip]{Zip}
	R.~Zippel, \emph{Probabilistic algorithms for sparse polynomials}, in: Symbolic and Algebraic Computation (EUROSAM '79), Lecture Notes in Comput. Sci.~72, Springer, Berlin, 1979, 216--226.
	
\end{thebibliography}
\end{document}